\documentclass[11pt,reqno]{amsart}
\usepackage[utf8]{inputenc}
\usepackage[T1]{fontenc}
\usepackage{lmodern}
\usepackage{amsmath,amssymb,amsthm,mathtools}
\usepackage{xcolor,hyperref}
\usepackage[margin=2.7cm]{geometry}
\usepackage{tikz}
\usepackage{pgfplots}
\usepackage{mathrsfs}
\usepackage{float}

\hypersetup{colorlinks=false,pdfborder={0 0 0}}

\newcommand{\RR}{\mathbb R}

\theoremstyle{plain}
\newtheorem{theorem}{Theorem}[section]
\newtheorem{proposition}[theorem]{Proposition}
\newtheorem{lemma}[theorem]{Lemma}

\theoremstyle{definition}

\newcommand{\Rd}{\mathbb R^d}
\newcommand{\Zd}{\mathbb Z^d}
\newcommand{\pc}{p_{\mathrm c}}
\newcommand{\ps}{p_{\mathrm S}}

\newcommand{\DeltaZ}{\Delta_{\Zd}}
\newcommand{\Gh}{\mathcal G_h}

\makeatletter
\renewenvironment{proof}[1][\proofname]{\par
  \pushQED{\qed}%
  \normalfont \topsep6\p@\@plus6\p@\relax
  \trivlist
  \item[\hskip\labelsep\bfseries #1\@addpunct{.}]\ignorespaces
}{%
  \popQED\endtrivlist\@endpefalse
}
\makeatother
\begin{document}

\title[Failure of the subcritical Liouville property]
{Failure of the subcritical Liouville property for the Lane--Emden equation on $\Zd$}
\thanks{\today}

\author{Nicolas Garay}

\author{Jorge Novoa}
\address{Departamento de Ingenier\'ia Matem\'atica, Universidad de Chile,
Santiago, Chile}

\date{November 2026}

\begin{abstract}
We study the existence and nonexistence of positive entire solutions of the Lane--Emden equation
\[
 -\Delta_{\Zd}u=u^p \quad\text{in }\Zd,
 \qquad d\ge3,\quad p>1.
\]
Let $\ps=d/(d-2)$ and $\pc=(d+2)/(d-2)$ denote the Serrin
and Sobolev exponents, respectively. We prove that there
exist $\delta_d,\varepsilon_d>0$ such that no positive
entire solution exists for $1<p<\ps+\delta_d$, whereas
positive solutions satisfying
$u(n)\asymp(1+|n|)^{2-d}$ exist for every
$\pc-\varepsilon_d\leq p<\pc$.
Hence both existence and nonexistence occur strictly
between the Serrin and Sobolev exponents. In particular,
the classical subcritical Liouville theorem does not
extend to the integer lattice, thereby disproving a
conjecture of Hua and Li.
Furthermore, we obtain an explicit leading-order
asymptotic formula for the amplitude of the constructed
solutions as $p\to\pc^-$.
\end{abstract}

\maketitle

\section{Introduction}

The Lane--Emden equation
\begin{equation}\label{eq:continuum}
 -\Delta u=u^p\quad\text{in }\Rd,
 \qquad d\ge3,\quad p>1,
\end{equation}
is a basic model in the study of nonlinear elliptic
equations. A fundamental question is to determine which
exponents $p>1$ admit positive entire classical solutions.
Two exponents play a central role:
\[
 \ps=\frac d{d-2},
 \qquad
 \pc=\frac{d+2}{d-2},
\]
called the Serrin exponent and the Sobolev critical
exponent, respectively.
\medskip

For the inequality $-\Delta u\ge u^p$ in $\Rd$, no positive
classical supersolution exists when $1<p\le\ps$; see
Mitidieri and Pohozaev~\cite{MP98}.
For the equation itself, Gidas and Spruck~\cite{GS}
proved the stronger nonexistence result for $1<p<\pc$.
At $p=\pc$, every positive solution is a translate and
dilation of the standard Aubin--Talenti bubble, by the
classification of Caffarelli, Gidas, and
Spruck~\cite{CGS}. For $p>\pc$, positive radial entire
solutions exist; see Joseph and Lundgren~\cite{JL}.
Thus in $\Rd$, the existence range is precisely
$[\pc,\infty)$.
\medskip

The same existence/nonexistence question can be studied on graphs.
Gu, Huang, and Sun \cite{GHS} established sharp volume
growth conditions for nonexistence of positive solutions
to the inequality $-\Delta_V u \geq u^{p}$ in $(V,\mu)$, an infinite, connected, locally finite weighted graph, where $-\Delta_V$ denotes the standard graph Laplacian on $V$.

Monticelli, Punzo, and Somaglia~\cite{MPS} obtained
further nonexistence criteria allowing potentials and
using estimates for the Laplacian of a distance function.
More recently, Gu, Hao, Huang, and Sun~\cite{GHHS}
developed Green function criteria and capacitary methods
for Lane--Emden inequalities.
\medskip

In this paper we consider the integer lattice $\Zd$, and the Lane--Emden problem
\begin{equation}\label{eq:problem}
 -\Delta_{\Zd}u(n)=u(n)^p,
 \quad n\in\Zd,\qquad u>0.
\end{equation}
with the Laplacian
\[
 -\Delta_{\Zd}u(n)
 :=\sum_{j=1}^d
   \bigl(2u(n)-u(n+e_j)-u(n-e_j)\bigr),
\]

\medskip

For the corresponding inequality
$-\Delta_{\Zd}u\ge u^p$, the existence range is completely
determined: positive entire supersolutions exist
precisely when $p>\ps$; see
\cite[Example~5.1 and Theorem~6.1]{MPS} and
\cite[Theorems~8.4 and~8.6]{GHHS}.
In particular, the Serrin nonexistence range obtained
from \cite{GHS} is optimal for the inequality.
This does not determine the existence range for
\eqref{eq:problem}, since a positive supersolution need
not give a positive solution of the equation.
\medskip

For equation \eqref{eq:problem}, Hua and Li \cite{HL} proved
attainment of discrete Sobolev minima in the
supercritical range and obtained positive solutions
for $p>\pc$.
Chen, Hua, and Zhou~\cite{CHZ} studied Lane--Emden
equations with Hardy-type potentials on $\Zd$.
For the unweighted equation, their results give
nonexistence for $1<p\le\ps$ and existence for $p>\pc$,
while leaving the intermediate range unresolved.
He and Ji~\cite[Theorem~1.8]{HJ} subsequently established
existence at $p=\pc$.
These results therefore leave the region $\ps<p<\pc$ open for the classification
of existence and nonexistence parameters for the Lane--Emden problem \eqref{eq:problem}.
\medskip

In the remark following \cite[Theorem~5]{HL}, Hua and
Li conjectured that the classical subcritical Liouville
theorem extends to $\Zd$, in the sense that every nonnegative entire solution of \eqref{eq:problem} is trivial ($u \equiv 0$) for $1<p<\pc$.
\medskip

Our main result disproves this conjecture in every
dimension $d\ge3$: positive solutions exist throughout
an interval immediately below $\pc$.
We also show that nonexistence persists in an interval
strictly beyond $\ps$.
Consequently, if existence and nonexistence are separated
by a single critical exponent, that exponent must lie
strictly between $\ps$ and $\pc$.

\medskip

The solutions that we will be seeking, for the existence part of our main theorem, have the decay of the
fundamental solution of the discrete Laplacian.
More precisely, let $\Phi>0$ satisfy
\[
 -\DeltaZ\Phi=\delta_0,
 \qquad
 \Phi(n)\longrightarrow0
 \quad\text{as }|n|\to\infty.
\]
This function satisfies
$\Phi(n)\asymp(1+|n|)^{2-d}$ (see
\cite[Section~4.3]{LL}).
We will call a positive solution \emph{fast-decaying} if
there exist constants $c,C>0$ such that
\begin{equation}\label{eq:fast}
 c\Phi(n)\le u(n)\le C\Phi(n),
 \qquad n\in\Zd.
\end{equation}
We can now state our main result.

\begin{theorem}\label{thm:main}
For every $d\ge3$, there exist $\delta_d,\varepsilon_d>0$
such that the following hold.
\begin{enumerate}
 \item Equation~\eqref{eq:problem} has no positive entire
 solution for $1<p<\ps+\delta_d$.
 \item For every $\pc-\varepsilon_d\le p<\pc$,
 equation~\eqref{eq:problem} admits a positive fast-decaying
 solution $u_p$. Moreover, these solutions can be chosen
 so that
 \begin{equation}\label{eq:amplitude-asymptotics}
  \|u_p\|_\infty\sim
  \left(\frac{4(d-2)^2(d+1)}{d}(\pc-p)\right)^{\frac{d-2}{4}},
  \qquad p\to\pc^-.
 \end{equation}
\end{enumerate}
\end{theorem}

\medskip

Thus both existence and nonexistence occur strictly
between the Serrin and Sobolev exponents.
Although positive supersolutions exist for every
$p>\ps$, the equation still has no positive entire
solution for exponents sufficiently close to $\ps$.
On the other hand, the existence of fast-decaying
solutions below $\pc$ shows that the classical subcritical nonexistence theorem fails on $\Zd$.
Combining part (2) with the known critical and
supercritical results gives existence of positive
entire solutions for every $p\ge\pc-\varepsilon_d$.

\medskip

The ranges described in Theorem \ref{thm:main} are illustrated in the following figure.

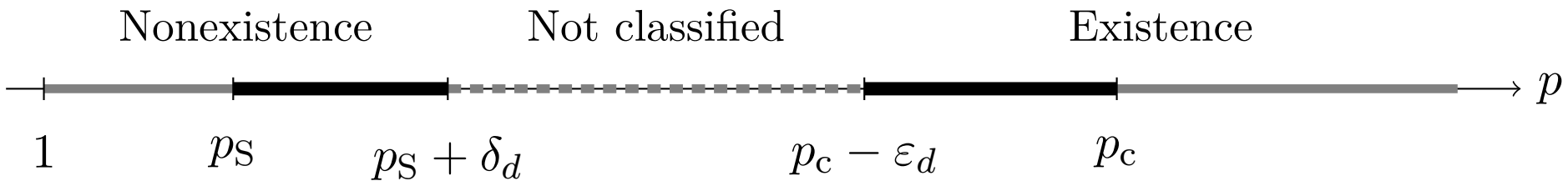
\begin{figure}[H]
\centering
\begin{tikzpicture}[x=1cm,y=1cm]
    \draw[->] (0,0) -- (12,0) node[right] {$p$};

    \draw[line width=2pt,gray] (0.3,0) -- (1.8,0);

    \draw[line width=3pt] (1.8,0) -- (3.5,0);

    \draw[line width=2pt,densely dashed,gray]
        (3.5,0) -- (6.8,0);

    \draw[line width=3pt] (6.8,0) -- (8.8,0);

    \draw[line width=2pt,gray] (8.8,0) -- (11.5,0);

    \node[above=7pt] at (1.9,0)
        {\small Nonexistence};
    \node[above=7pt] at (5.15,0)
        {\small Not classified};
    \node[above=7pt] at (9.15,0)
        {\small Existence};

    \foreach \x in {0.3,1.8,3.5,6.8,8.8}
        \draw (\x,-0.09) -- (\x,0.09);

    \node[below=7pt] at (0.3,0) {$1$};
    \node[below=7pt] at (1.8,0) {$\ps$};
    \node[below=7pt] at (3.5,0) {$\ps+\delta_d$};
    \node[below=7pt] at (6.8,0) {$\pc-\varepsilon_d$};
    \node[below=7pt] at (8.8,0) {$\pc$};
\end{tikzpicture}
\caption{Existence and nonexistence ranges for positive
entire solutions of \eqref{eq:problem}. The thicker
segments indicate the extensions established in
Theorem~\ref{thm:main}.}
\label{fig:exponent-ranges}
\end{figure}

Our main result does not classify the remaining exponents
\[
 \ps+\delta_d\le p<\pc-\varepsilon_d,
\]
and it ends up being an open problem for \eqref{eq:problem}.

\medskip

Our nonexistence proof relies on a blow-up argument.
We first show that positive solutions cannot have
arbitrarily small norm when their exponents
remain in a compact subinterval of $(1,\pc)$, since otherwise, by a rescaling argument, would produce a positive entire solution
of the equation \eqref{eq:continuum} with exponent strictly less than $\pc$, contradicting the theorem of Gidas and Spruck.
This lower bound, together with a uniform upper bound,
allows us to take the limit of suitably translated
solutions as their exponents approach $\ps$.
Nonexistence at the Serrin exponent for \eqref{eq:problem} then excludes
solutions for nearby exponents.

\medskip

For the existence of solutions with exponents lower than $\pc$, we restrict an Aubin--Talenti bubble $U$
to the lattice $h\Zd$ and seek a small correction
$\phi_h$ satisfying
\[
 -\Delta_h(U+\phi_h)
 =(U+\phi_h)^{\pc-\varepsilon_h}.
\]
We determine $\phi_h$ and the exponent adjustment
$\varepsilon_h$ simultaneously by a contraction
argument. By our arguments, $\varepsilon_h > 0$,
so the resulting exponents lie strictly below $\pc$.
Continuity of $\varepsilon_h$ then provides every
exponent in a fixed interval below $\pc$, and rescaling
returns the corresponding solutions to \eqref{eq:problem}.
\medskip

The paper is organized as follows.
Section~\ref{sec:preliminaries} collects the
preliminary results.
Section \ref{sec:nonexistence} proves that nonexistence
persists beyond the Serrin exponent.
Section \ref{sec:subcritical-existence} constructs the
subcritical solutions and completes the proof of
Theorem~\ref{thm:main}.

\section{Preliminaries}\label{sec:preliminaries}

First we recall two standard facts from potential theory on $\Zd$ which will be necessary for our results.
We begin with a discrete maximum principle (see \cite[Section~6.2]{LL} for the harmonic case) with a condition at infinity.

\begin{lemma}[Maximum principle]\label{lem:maximum-principle}
Let $v:\Zd\to\mathbb R$ satisfy
\[
 -\DeltaZ v\ge0\quad\text{in }\Zd,
 \qquad
 \liminf_{|n|\to\infty}v(n)\ge0.
\]
Then $v\ge0$ in $\Zd$. Moreover, if $v(n_0)=0$
for some $n_0\in\Zd$, then $v\equiv0$.
\end{lemma}

\begin{proof}
Suppose that $v(n) < 0$ for some $n \in \Zd$, in this case the infimum must be negative, and since $\liminf_{|n|\to\infty}v(n)\ge0$ we can conclude that  the infimum must be attained at some point $n_0 \in \Zd$.

Consequently, since $v(n_0 \pm e_j) \geq v(n_0)$ for every $j \in \{1,\dots,d\}$, it follows that $-\Delta_{\Zd} v(n_0) \leq 0 $, but since we are assuming that $-\Delta_{\Zd} v(n_0) \geq 0$, it follows that the equality must hold and in particular $v(n_0 \pm e_j) = v(n_0)$ for every $j$, and hence by repeating the same argument with every neighbor makes $v(n) \equiv v(n_0)$ constant, which contradicts the condition at infinity, hence we conclude that $v \geq 0 $ in $\Zd$.

Using the same arguments by assuming that there exists $n_0$ such that $v(n_0) = 0$ we can conclude that $v \equiv v(n_0) = 0 $.
\end{proof}

Now we recall some estimates for the Green function in $\Zd$, which will be necessary for our definition of \textit{fast-decaying} solutions; see
\cite[Section~4.3]{LL} for a proof of these results.

\begin{lemma}[Green function estimates]\label{lem:green-estimates}
Let $d\ge3$. There exists a unique function
$\Phi:\Zd\to\mathbb R$ satisfying
\[
 -\DeltaZ\Phi=\delta_0,\qquad
 \Phi(n)\longrightarrow0\quad\text{as }|n|\to\infty.
\]
This function is positive and satisfies
\begin{equation}\label{eq:basic-green}
 \Phi(n)\asymp(1+|n|)^{2-d},\qquad
 |\Phi(n+e_j)-\Phi(n)|\le C(1+|n|)^{1-d},
\end{equation}
for every $n\in\Zd$ and $j=1,\ldots,d$, with constants
depending only on $d$. Moreover, as $|n|\to\infty$,
\begin{equation}\label{eq:green-asymptotic}
 \Phi(n)=c_d|n|^{2-d}+O(|n|^{-d}),\qquad
 c_d=\frac{\Gamma(d/2-1)}{4\pi^{d/2}}.
\end{equation}
\end{lemma}
\bigskip

For $\lambda > 0$, let $\Zd_\lambda := \lambda \Zd$, which we will refer to as the rescaled lattice or the refinement of $\Zd_{\lambda}$. In this space we can define the rescaled laplacian
\begin{equation}\label{eq:rescaled-laplacian}
 (-\Delta_\lambda w)(x)
 :=\lambda^{-2}\sum_{j=1}^d
 \bigl(2w(x)-w(x+\lambda e_j)-w(x-\lambda e_j)\bigr),
 \qquad x\in\Zd_\lambda.
\end{equation}

\medskip

In the rescaled lattices, we can find the Green kernel of $-\Delta_\lambda$ using the Green kernel for $-\Delta_{\Zd}$. The next lemma gives the definition of this new Green kernel and also some useful bounds.

\begin{lemma}
\label{lem:rescaled-poisson}
Let $0<\lambda\le1$. Then there exists a unique function $G_\lambda: \Zd_\lambda \to \RR$ satisfying
\begin{equation}\label{new_problem}
    -\Delta_\lambda G_\lambda
 =\lambda^{-d}\mathbf1_{\{0\}} ,\qquad  G_\lambda(x)\longrightarrow0
 \quad\text{as }|x|\to\infty,
\end{equation}
and is given by
\begin{equation}\label{eq:rescaled-green-kernel}
 G_\lambda(\lambda n):=\lambda^{2-d}\Phi(n).
\end{equation}
If $f:\Zd_\lambda\to\mathbb R$ satisfies
$|f(x)|\le M(1+|x|)^{-d-1}$, then the problem
\[
 -\Delta_\lambda w=f\quad\text{on }\Zd_\lambda,
 \qquad w(x)\longrightarrow0\quad\text{as }|x|\to\infty,
\]
has a unique solution $w=\mathcal G_\lambda f$, where
\begin{equation}\label{eq:rescaled-green-operator}
 \begin{aligned}
 (\mathcal G_\lambda f)(x)
 :=\lambda^d\sum_{y\in\Zd_\lambda}G_\lambda(x-y)f(y).
 \end{aligned}
\end{equation}
Moreover,
\begin{equation}\label{eq:rescaled-poisson-bounds}
 |w(x)|\le CM(1+|x|)^{2-d},\qquad
 \frac{|w(x+\lambda e_j)-w(x)|}{\lambda}
 \le CM(1+|x|)^{1-d},
\end{equation}
where $C$ depends only on $d$.
\end{lemma}

Its proof is rather lengthy, so we'll demonstrate it in Appendix \ref{appendix_1}.

\medskip

Throughout the proofs, we work with functions defined
on lattices $\Zd_\lambda$ with different spacings.
To compare these functions, we extend them to the common
domain $\Rd$ by multilinear interpolation.
\medskip

More precisely, for $u:\Zd_\lambda\to\mathbb R$, define
\[
 (I_\lambda u)\bigl(\lambda(n+t)\bigr)
 :=\sum_{\sigma\in\{0,1\}^d}
 u\bigl(\lambda(n+\sigma)\bigr)
 \prod_{i=1}^d\theta_{\sigma_i}(t_i),
 \qquad n\in\Zd,\quad t\in[0,1]^d,
\]
where $\theta_0(s)=1-s$ and $\theta_1(s)=s$.
The points $\lambda(n+\sigma)$ are the vertices of the
cube $\lambda(n+[0,1]^d)$, and each function
$\theta_{\sigma_i}(t_i)$ is the corresponding interpolation weight.
\medskip

The following lemma records the properties of $I_\lambda$ needed
in the subsequent arguments.

\begin{lemma}[Multilinear interpolation]
\label{lem:interpolation}
Let $\lambda>0$ and $u:\Zd_\lambda\to\mathbb R$.
Then $I_\lambda u$ is continuous, satisfies
$\left.(I_\lambda u)\right|_{\Zd_\lambda}=u$,
and preserves upper and lower bounds.
\medskip

Furthermore, the following statements hold:
\begin{enumerate}
    \item Let $R>\sqrt d\,\lambda$. If
    \begin{equation}\label{ineq_s}
        |u(x+\lambda e_j)-u(x)|\le L\lambda
    \end{equation}
    for some $L\ge0$ and every $x\in\Zd_\lambda$ such that
    $x,x+\lambda e_j\in B_{2R}$, and $j=1,\ldots,d$,
    then
    \[
    |I_\lambda u(x)-I_\lambda u(y)|
    \le \sqrt d\,L|x-y|,
    \qquad x,y\in B_R.
    \]

    \item If, for some $L\ge0$,
    \begin{equation}\label{eq:interpolation-edge-bound}
    |u(x+\lambda e_j)-u(x)|\le L\lambda,
    \qquad
    x\in\Zd_\lambda,\quad j=1,\ldots,d,
    \end{equation}
    then
    \begin{equation}\label{eq:interpolation-lipschitz}
    |I_\lambda u(x)-I_\lambda u(y)|
    \le \sqrt d\,L|x-y|,
    \qquad x,y\in\Rd.
    \end{equation}

    \item Suppose that $0<\lambda\le1$ and
    \begin{equation}\label{conditions_3}
        |u(x)|\le M(1+|x|)^{2-d},
    \qquad
    \frac{|u(x+\lambda e_j)-u(x)|}{\lambda}
    \le M(1+|x|)^{1-d},
    \end{equation}
    for all $x\in\Zd_\lambda$ and $j=1,\ldots,d$.
    Then
    \begin{equation}\label{eq:interpolation-weighted-bounds}
    |I_\lambda u(x)|\le CM(1+|x|)^{2-d},
    \qquad
    |\nabla I_\lambda u(x)|
    \le CM(1+|x|)^{1-d},
    \end{equation}
    where the gradient estimate holds for a.e. $x \in \Rd$ and the constants $C$ depend only on $d$.
\end{enumerate}
\end{lemma}

Its proof will be given in Appendix \ref{app:multilinearl_int}.

\medskip

The following interior estimate is a rescaled form of
\cite[Theorem~6.3.8(a)]{LL},  which will be necessary to prove the uniform lower bound for any sequence of positive solutions with exponents $p_k \to p_* \in (1,p_c)$.

\begin{proposition}[Interior estimate]
\label{prop:interior-harmonic}
Let $\lambda>0$ and $R\ge2\lambda$. If
$q:\Zd_\lambda\to\mathbb R$ satisfies $-\Delta_\lambda q=0$ in
$\Zd_\lambda\cap B_{4R}$, then
\[
 |q(x+\lambda e_j)-q(x)|
 \le C\frac{\lambda}{R}\sup_{\Zd_\lambda\cap B_{4R}}|q|,
 \qquad x\in\Zd_\lambda\cap B_{2R},\ j=1,\ldots,d,
\]
where $C$ depends only on $d$.
\end{proposition}

\begin{proof}
Fix $x\in\Zd_\lambda\cap B_{2R}$ and set
$N=\lfloor R/\lambda\rfloor$ and $\widetilde q(n)=q(x+\lambda n)$.
Let $D_N=\{n\in\Zd:|n|<N\}$ and denote by $D_N^+$ its union
with its nearest-neighbor boundary (and hence $|n| < N+1$ for any point in $D_N^{+}$). With this is direct that
\[
 |x+\lambda n|\le 2R+\lambda(N+1)\le 3R+\lambda<4R,\quad \forall n \in D_N^+.
\]

Notice that $\widetilde q $ is harmonic in $D_N$, since by the last inequality 
\[
 (-\DeltaZ\widetilde q)(n)
 =\lambda^2(-\Delta_\lambda q)(x+\lambda n)=0,\qquad n \in D_N.
\]
Since
$x+\lambda D_N^+\subset\Zd_\lambda\cap B_{4R}$, we also have
$\sup_{D_N^+}|\widetilde q|\le\sup_{\Zd_\lambda\cap B_{4R}}|q|$.
\medskip

By \cite[Theorem~6.3.8(a)]{LL}, there exists some $N_0$ such that for every $N\geq N_0$,
\[
 |\widetilde q(e_j)-\widetilde q(0)|
 \le \frac{C}{N}\sup_{D_N^+}|\widetilde q|.
\]

For $2\le N<N_0$, both $0$ and $e_j$ belong to $D_N$, so
\[
 |\widetilde q(e_j)-\widetilde q(0)|
 \le 2\sup_{D_N^+}|\widetilde q|
 \le \frac{2N_0}{N}\sup_{D_N^+}|\widetilde q|.
\]
Increasing $C$ to at least $2N_0$ therefore gives the same
estimate for every $N\ge2$.

Finally, since $R/\lambda\ge2$, we have
$N\ge R/\lambda-1\ge R/(2\lambda)$. By the definition of
$\widetilde q$ and the bound on its supremum,
\[
 |q(x+\lambda e_j)-q(x)|
 =|\widetilde q(e_j)-\widetilde q(0)|
 \le \frac{2C \lambda}{R}
       \sup_{\Zd_\lambda\cap B_{4R}}|q|.
\]
\end{proof}

Both the nonexistence and existence arguments that we will use involve passing to the limit in the equations as $h\to 0$ (with $h$ the parameter associated with $\Zd_h$), this is what we show next.

\begin{lemma}
\label{lem:poisson-compactness}
Let $h_k\to0$, with $0<h_k\le1$, and suppose
\[
 -\Delta_{h_k}v_k=f_k \qquad\text{on }\Zd_{h_k}.
\]
Then the following hold.
\begin{enumerate}
 \item[(i)] If, for every $R>0$,
 \[
  \sup_k\sup_{\Zd_{h_k}\cap B_R}
       (|v_k|+|f_k|)<\infty,
 \]
 then a subsequence of $I_{h_k}v_k$ converges locally
 uniformly in $\Rd$ to a locally Lipschitz function $v$.

 \item[(ii)] If each $v_k$ tends to zero at infinity and
 \[
  |f_k(x)|\le M(1+|x|)^{-d-1},
  \qquad x\in\Zd_{h_k}
 \]
 uniformly in $k$, then the same compactness conclusion
 holds. Moreover, every such limit satisfies
 \begin{equation}\label{eq:poisson-limit-decay}
  |v(x)|\le CM(1+|x|)^{2-d},\qquad
  |\nabla v(x)|\le CM(1+|x|)^{1-d},
 \end{equation}
 where the gradient bound holds almost everywhere
 and $C$ depends only on $d$.
\end{enumerate}
In either case, if $f_k$ converges locally uniformly
on $\Zd_{h_k}$ to a continuous function $f$ along the
selected subsequence, then $-\Delta v=f$ in the
distributional sense.
\end{lemma}

\begin{proof} We first prove (i). Fix $R>0$ and put
$$ M_R := \sup_k \sup_{x \in \Zd_{h_k} \cap B_{4R}} (|v_k(x)| + |f_k(x)|) < \infty,$$
and also set
\[
 f_{k,R}=f_k \mathbf1_{B_{4R}},\qquad
 w_k:=\mathcal G_{h_k}f_{k,R},\qquad q_k=v_k-w_k.
\]
Since $|f_k|\leq M_R$ on $\Zd_{h_k} \cap B_{4R}$, then
\[
 |f_{k,R}(x)|\le M_R (1+4R)^{d+1}(1+|x|)^{-d-1}, \quad x \in \Zd_{h_k}.
\]
Therefore, by Lemma \ref{lem:rescaled-poisson} we have
$-\Delta_{h_k}w_k=f_{k,R}$, $|w_k|\le C_R$, and
\[
 |w_k(x+h_ke_j)-w_k(x)|\le C_Rh_k.
\]
On $B_{4R}$, both equations for $v_k$ and $w_k$ have
the same right-hand side, so $q_k$ is discrete harmonic
there. Moreover, $|q_k|\le M_R+C_R$.
Since $R\ge2h_k$ for all sufficiently large $k$,
Proposition \ref{prop:interior-harmonic} gives
\[
 |q_k(x+h_ke_j)-q_k(x)|\le C_Rh_k, 
 \qquad x\in\Zd_{h_k}\cap B_{2R}.
\]
Since $v_k = q_k + w_k$, for $x \in \Zd_{h_k} \cap B_{2R} $ is direct that
$$ |v_k(x+h_ke_j) - v_k(x)| \leq |q_k(x+h_ke_j)-q_k(x)| +|w_k(x+h_ke_j)-w_k(x)| \leq 2C_R h_k, $$
with this, by Lemma \ref{lem:interpolation} it follows that $I_{h_k} v_k$ verifies,
$$ |I_{h_k} v_k(x+h_k e_j) - I_{h_k} v_k(x)| \leq C_{d,R} h_k,$$
hence by taking a sufficiently large $k$ such that $\sqrt{d} h_k < R$, by Lemma \ref{lem:interpolation} we can conclude
$$ |I_{h_k} v_k(x) - I_{h_k} v_k(y)|\leq C_{d,R} \sqrt{d} |x-y|,\quad x,y \in B_{R}.$$
but since $R>0$ is arbitrary, we conclude that $I_{h_k}v_k$ is uniformly Lipschitz on every fixed ball.
\medskip

With this we can apply Arzel\`a--Ascoli. First apply Arzel\`a--Ascoli on $\overline B_1$, for which we can find a convergent subsequence; next we redefine $I_{h_k}v_k$ using that subsequence, after that, we extract a further
subsequence converging uniformly on $\overline B_2$,
and continue in this way.

Taking the $m$th term of the
$m$th subsequence gives a diagonal subsequence converging
locally uniformly on $\Rd$ to a function $v$.
The uniform Lipschitz bounds on each ball pass to the
limit, so $v$ is locally Lipschitz.

\medskip

Now suppose that, along this subsequence, $f_k$ converges locally
uniformly on $\Zd_{h_k}$ to $f$. Given $\zeta\in C_c^\infty(\Rd)$,
multiply the equation by $\zeta$ and sum over $\Zd_{h_k}$.
Since $I_{h_k} v_k =v_k$ in $\Zd_{h_k}$, summation by parts gives
\[
 h_k^d\sum_{x\in\Zd_{h_k}}I_{h_k} v_k(x)(-\Delta_{h_k}\zeta)(x)
 =
 h_k^d\sum_{x\in\Zd_{h_k}}f_k(x)\zeta(x).
\]
Taylor's formula gives $-\Delta_{h_k}\zeta\to-\Delta\zeta$
uniformly. Since $h_k\le1$, both sums are supported in a
fixed compact set. On this set, the convergence of $I_{h_k} v_k$, $f_k$ and $-\Delta_{h_k}\zeta$ gives uniform convergence of the products to  $v(-\Delta\zeta)$ and $f\zeta$, respectively, at the points that also belong to $\Zd_{h_k}$. 

Passing to the limit gives
\[
 \int_{\Rd}v(-\Delta\zeta)\,dx=\int_{\Rd}f\zeta\,dx.
\]
This proves $-\Delta v=f$ in the distributional sense.
\medskip

We now prove (ii). Since
$v_k$ tends to zero at infinity, uniqueness in
Lemma~\ref{lem:rescaled-poisson} gives
$v_k=\mathcal G_{h_k}f_k$. Using
$|f_k(x)|\le M(1+|x|)^{-d-1}$ in
\eqref{eq:rescaled-poisson-bounds}, we obtain
\[
 |v_k(x)|\le CM(1+|x|)^{2-d},\qquad
 \frac{|v_k(x+h_ke_j)-v_k(x)|}{h_k}
 \le CM(1+|x|)^{1-d}.
\]
Hence, by  Lemma \ref{lem:interpolation} we can conclude that
\[
 |I_{h_k} v_k (x)|\le CM(1+|x|)^{2-d},\qquad
 |\nabla I_{h_k}v_k(x)|\le CM(1+|x|)^{1-d}
 \quad\text{for a.e. }x\in\Rd.
\]
Since $I_{h_k}v_k$ converges locally uniformly to $v$,
taking the limit yields
\[
 |v(x)|\le CM(1+|x|)^{2-d},\qquad x\in\Rd.
\]

For the bound with $\nabla v$, fix a ball $B_r(x)$. The segment
joining any two points $y,z\in B_r(x)$ lies in the ball,
so the gradient estimate for $I_{h_k}v_k$ gives
\[
 |I_{h_k}v_k(y)-I_{h_k}v_k(z)|
 \le CM\left(\sup_{\xi\in B_r(x)}(1+|\xi|)^{1-d}\right)
       |y-z|.
\]
Letting $k\to\infty$ gives the same bound for $v$
on $B_r(x)$. At a point $x$ where $\nabla v$ is well defined,
this bound implies
\[
 |\nabla v(x)|
 \le CM\sup_{\xi\in B_r(x)}(1+|\xi|)^{1-d}.
\]
As $r\downarrow0$, the supremum tends to $(1+|x|)^{1-d}$.
Since $v$ is locally Lipschitz, it is differentiable
almost everywhere, which completes the proof of
\eqref{eq:poisson-limit-decay}.
\end{proof}

\medskip

We finish this section with two facts specific to the Lane--Emden problem \eqref{eq:problem}, which will be used in the nonexistence argument of the next section.

\medskip

Firstly, every nonnegative solution of \eqref{eq:problem} is bounded. Indeed, the nonnegativity of its values gives
\[
 u(n)^p
 =2d\,u(n)-\sum_{j=1}^d
       \bigl[u(n+e_j)+u(n-e_j)\bigr]
 \le2d\,u(n),
\]
and hence
\begin{equation}\label{eq:amplitude-upper}
 u(n)^{p-1}\le2d.
\end{equation}

We conclude this section with the known nonexistence
result in the Serrin range, which will serve as the
starting point for extending nonexistence beyond $\ps$.
It follows from the criterion of Gu, Huang, and
Sun~\cite[Theorem~1.2]{GHS} and is also established
for the unweighted equation by Chen, Hua, and
Zhou~\cite[Theorem~1.1(iii)]{CHZ}.

\begin{lemma}\label{lem:serrin}
Equation~\eqref{eq:problem} has no positive entire solution
for $1<p\le\ps$.
\end{lemma}

\section{Nonexistence beyond the Serrin exponent}\label{sec:nonexistence}

First, we show that the amplitudes of positive solutions remain bounded away from zero along any sequence of exponents converging to a subcritical value.

\begin{lemma}[Uniform lower bound]
\label{lem:amplitude-lower}
Let $p_k>1$ such that $p_k\to p_*\in(1,\pc)$, and let $(u_k)_k$
be a sequence of positive entire solutions of
\[
 -\DeltaZ u_k=u_k^{p_k}\quad\text{in }\Zd.
\]
Then
\begin{equation}\label{eq:amplitude-lower}
 \liminf_{k\to\infty}\|u_k\|_\infty>0.
\end{equation}
\end{lemma}

\begin{proof}
Suppose by contradiction that this is not the case, hence, passing to a subsequence if necessary, we may assume that
\[
 M_k:=\|u_k\|_\infty\longrightarrow0.
\]
By translating each solution, we may also assume that
$u_k(0)\ge M_k/2$.
\medskip

To normalize both the amplitude of the solutions and the equation, define
\[
 h_k=M_k^{(p_k-1)/2},\qquad
 v_k(h_kn)=M_k^{-1}u_k(n),\quad n\in\Zd.
\]
Since $p_k\to p_*>1$ and $M_k\to0$, for all sufficiently
large $k$ we have
\[
 p_k-1\ge\frac{p_*-1}{2},
 \qquad 0<M_k\le1.
\]
Consequently,
\[
 0<h_k\le M_k^{(p_*-1)/4}\longrightarrow0.
\]
From now on
we will assume without loss of generality that $h_k\le1$ for every $k$. Moreover,
\[
 0<v_k\le1,\qquad v_k(0)\ge\frac12.
\]

The choice of $h_k$ gives $h_k^2=M_k^{p_k-1}$, and thus \eqref{eq:rescaled-laplacian} yields
\[
 \begin{aligned}
 (-\Delta_{h_k}v_k)(h_kn)
 &=h_k^{-2}M_k^{-1}(-\DeltaZ u_k)(n)\\
 &=h_k^{-2}M_k^{p_k-1}v_k(h_kn)^{p_k}
 =v_k(h_kn)^{p_k}.
 \end{aligned}
\]

Since $0<v_k\le1$, both $v_k$ and $v_k^{p_k}$ are uniformly
bounded. By Lemma~\ref{lem:poisson-compactness}, a subsequence
of $I_{h_k}v_k$ converges locally uniformly to a locally
Lipschitz function $v$. Furthermore, by the properties of $I_{h_k}$ we get
\[
 0\le v\le1,\qquad v(0)\ge\frac12.
\]
Since $p_k\to p_*$ and $v_k\to v$ locally uniformly on $\Zd_{h_k}$, $v_k^{p_k}$ converge locally uniformly to $v^{p_*}$ on $\Zd_{h_k}$. The same lemma gives
$-\Delta v=v^{p_*}$ in the distributional sense.
\medskip

Since $p_*>1$ and $v$ is locally Lipschitz, the right-hand
side is locally H\"older continuous. Interior elliptic
regularity \cite[Theorem~9.19]{GT} gives a classical
solution. The strong maximum principle, together with
$v\ge0$ and $v(0)\ge1/2$, gives $v>0$ on $\Rd$.
\medskip

Since $1<p_*<\pc$, this contradicts the Liouville theorem
of Gidas and Spruck \cite[Theorem 1.1]{GS}.
The contradiction proves \eqref{eq:amplitude-lower}.

\end{proof}

With bounds \eqref{eq:amplitude-lower} and \eqref{eq:amplitude-upper}, we can finally prove the first part of Theorem \ref{thm:main}.

\begin{proof}[Proof of Theorem \ref{thm:main} (1)]
We have to prove that for every $d\ge3$, there exists $\delta_d>0$ such that \eqref{eq:problem} has no positive entire solution for
\[
 1<p<\ps+\delta_d.
\]
Since the only nonnegative solution of \eqref{eq:problem} for $p \leq p_S$ is the trivial one, we will only need to exclude any positive solutions of \eqref{eq:problem} with exponents near $\ps$ from above.
\medskip

Suppose, by contradiction, that there exists a sequence of exponents $p_k > \ps$ such that $p_k \to p_S$, and a sequence of positive entire solutions $(u_k)_k$ of \eqref{eq:problem} with exponents $p_k$.

Since $p_k\to\ps\in(1,\pc)$, Lemma \ref{lem:amplitude-lower} and \eqref{eq:amplitude-upper} give some constants $c,C > 0$ independent of $k$, such that:
\[
 c\le\|u_k\|_\infty\le C.
\]
Without loss of generality we may assume that
$u_k(0)\ge c/2$.
\medskip

By Arzel\`a--Ascoli, there exists a subsequence of $(u_k)_k$, which we will denote the same, that converges locally uniformly on $\Zd$ to a function $u_*$ that satisfies
\[
 0\le u_*\le C,\qquad u_*(0)\ge c/2.
\]
Since every $u_k$ was a solution of \eqref{eq:problem}, is clear that passing through the limit as $k \to \infty$ yields,
$$ -\Delta_{\Zd} u_* (n) = u_*(n)^{p_S},\qquad \forall n \in \Zd,$$
Furthermore, since $u_*\ge0$ and $u_*(0)>0$, Lemma \ref{lem:maximum-principle} gives $u_*>0$, but this contradicts the fact that there are no positive entire solutions for $p=\ps$ in Lemma \ref{lem:serrin}.
\end{proof}

\section{Existence below the critical Sobolev exponent}\label{sec:subcritical-existence}

\subsection{An ansatz for solutions near the Sobolev exponent}

We will begin this section with the following observation, for every $p>1$, the change of variables
\begin{equation}\label{eq:exact-scaling}
 u(n)=h^{2/(p-1)}v(hn)
\end{equation}
gives the exact identity
\begin{equation}\label{eq:discrete_relation}
     -\DeltaZ u(n)-u(n)^p
 =h^{2p/(p-1)}
       \bigl(-\Delta_hv-v^p\bigr)(hn).
\end{equation}

This rescaling takes the problem on $\Zd$ and transforms it into one on $\Zd_h$, and the importance of this is that the discrete Laplacian $-\Delta_h$ converges (in some sense) to the classical Laplacian $-\Delta$ on $\mathbb{R}^d$ as $h \to 0^+$.

With this, we could construct solutions for the problem $-\Delta u = u^p$ starting with the discrete approximated counterpart $-\Delta_h u = u^p$, but since we want to show existence for parameters below the critical Sobolev exponent for \eqref{eq:problem}, we could go the other way around: start by a solution of $-\Delta u = u^{p}$ and transform it into a solution of $-\Delta_h u = u^p$, which by \eqref{eq:discrete_relation} would give a solution for $\eqref{eq:problem}$.

\medskip

Since we want solutions for $p < p_c$, the only type of solutions that we explicitly know for parameters near $p_c$ (in fact, taking $p = p_c$) for the problem in $\mathbb{R}^d$ are the \textit{Aubin--Talenti bubbles} \cite{CGS}.

\medskip

Let $\kappa=d-2$, and let $U$ be an \textit{Aubin--Talenti bubble} defined as
\begin{equation}\label{eq:bubble}
 U(x)=[d\kappa]^{\kappa/4}(1+|x|^2)^{-\kappa/2}.
\end{equation}
which is known to be a positive solution of the problem
\begin{equation}\label{eq:critical_bubble}
 -\Delta U=U^{\pc}\quad\text{in }\Rd,
\end{equation}
and, in fact, $U(x)\asymp(1+|x|)^{2-d}$ with
\begin{equation}\label{eq:inequality_U_derivative}
    |\partial^\alpha U(x)|\le C_\alpha(1+|x|)^{-\kappa-|\alpha|},
\end{equation}
for $|\alpha|\le6$.
\medskip

Since not necessarily $-\Delta_{\Zd} U|_{\Zd} = (U|_{\Zd})^{p}$ for some $p<p_c$, our candidates for solutions will be perturbations of this function, namely
\[
 v=U+\phi,
\]
where $\phi$ is a function small relative to $U$. The error of this ansatz (how much our candidate deviates from being a solution) is, for some $\varepsilon$ a small real parameter, given by
\[
 \mathscr F_h(\phi,\varepsilon)
 :=-\Delta_h(U+\phi)-(U+\phi)^{\pc-\varepsilon}.
\]
To expand this expression, set
\[
 g:=U^{\pc}\log U,\qquad
 L_h\phi:=-\Delta_h\phi-\pc U^{\pc-1}\phi.
\]
We will also denote the discretization error of the Talenti bubble, for the problem with exponent $p_c$, by
\[
 E_h:=-\Delta_hU-U^{\pc},
\]
and a nonlinear remainder by
\[
 r(\phi,\varepsilon)
 :=(U+\phi)^{\pc-\varepsilon}
       -U^{\pc}-\pc U^{\pc-1}\phi+\varepsilon g.
\]

With these definitions, we can deduce the following properties in relation to the expansion of $\mathscr F_h$.

\begin{proposition}\label{prop:approximate-profile}
There exist $\varepsilon_0,C>0$ such that, for every
$0<h\le1$, $|\varepsilon|\le\varepsilon_0$, and
$\phi:\Zd_h\to\mathbb R$ satisfying $|\phi|\le U/2$,
\begin{equation}\label{eq:exponent-error}
 \mathscr F_h(\phi,\varepsilon)
 =E_h+L_h\phi+\varepsilon g-r(\phi,\varepsilon).
\end{equation}
Moreover,
\begin{equation}\label{eq:consistency}
 E_h=-\frac{h^2}{12}\sum_{j=1}^d\partial_j^4U
       +O\bigl(h^4(1+|x|)^{-d-4}\bigr),
\end{equation}
and
\begin{equation}\label{eq:pointwise-remainder}
 |r(\phi,\varepsilon)(x)|
 \le C\left(\frac{|\phi(x)|}{U(x)}+|\varepsilon|\right)^2
                       (1+|x|)^{-d-1}.
\end{equation}
All estimates are uniform in $h$, $\varepsilon$, and $\phi$
under the stated assumptions.
\end{proposition}

Its proof will be given in Appendix \ref{app:approximate-profile}.

\bigskip

By \eqref{eq:exponent-error}, finding $h>0$ sufficiently small, $\phi_h$ and $\varepsilon_h$ such that $\mathscr F_h(\phi_h,\varepsilon_h)=0$ is equivalent to finding solutions of
\begin{equation}\label{eq:correction-equation}
 L_h\phi+\varepsilon g=-E_h+r(\phi,\varepsilon).
\end{equation}
In this way, we could study the operator $\phi \mapsto L_h \phi + \varepsilon g$, study its invertibility and see if we can find solutions to fixed points problem regarding that operator, which could end up giving an answer to the existence of solutions for \eqref{eq:correction-equation}.

\bigskip

\subsection{The normalized linear problem}

We will begin by introducing the weighted spaces in which we will solve \eqref{eq:correction-equation}. Their weights are necessary since we want to preserve the same decay of the function $U$ (and in fact, make our candidates $v = U+\phi$ \textit{fast--decaying} solutions).
\medskip

Let $\rho(x)=1+|x|$ and define the Banach spaces
\[
 \begin{aligned}
 X_h&=\bigl\{\phi:\Zd_h\to\mathbb R\
   \text{even in each coordinate}:\
   \|\phi\|_{X_h}:=
   \sup_{\Zd_h}\rho^\kappa|\phi|<\infty\bigr\},\\
 Y_h&=\bigl\{f:\Zd_h\to\mathbb R\
   \text{even in each coordinate}:\
   \|f\|_{Y_h}:=
   \sup_{\Zd_h}\rho^{d+1}|f|<\infty\bigr\}.
 \end{aligned}
\]
We also set
$\mathcal E_h:=X_h\times\mathbb R$, with its norm defined by
\[
 \|(\phi,\varepsilon)\|_h
 :=\|\phi\|_{X_h}+|\varepsilon|.
\]

We can prove the following properties for the functions in $X_h$.

\begin{proposition}[Uniform weighted estimates]
\label{prop:weighted-estimates}
There exist constants $C_0,C>0$ and
$\delta_0\in(0,\varepsilon_0]$, independent of $0<h\le1$,
such that
\begin{equation}\label{eq:kernel_f_Xh}
     \|\mathcal G_hf\|_{X_h}\le C\|f\|_{Y_h},
 \qquad f\in Y_h,
\end{equation}
and
\begin{equation}\label{eq:relative-bound}
 |\phi(x)|\le C_0\|\phi\|_{X_h}U(x)
 \qquad \phi\in X_h,\  \ x\in\Zd_h .
\end{equation}
If $a=(\phi,\varepsilon)\in\mathcal E_h$ satisfies
$\|a\|_h\le\delta_0$, then
\begin{equation}\label{eq:comparison_U}
    \frac12U\le U+\phi\le\frac32U.
\end{equation}
Moreover, for $\|a\|_h,\|b\|_h\le\delta_0$,
\begin{equation}\label{eq:source-norms}
 \begin{aligned}
 \|E_h\|_{Y_h}&\le Ch^2,\qquad \|r(a)\|_{Y_h}\le C\|a\|_h^2,\\
 \|r(a)-r(b)\|_{Y_h}
 &\le C(\|a\|_h+\|b\|_h)\|a-b\|_h.
 \end{aligned}
\end{equation}
\end{proposition}

\begin{proof}
Let $f \in Y_h$, then, by definition,
$$ |f(x)| \leq \|f\|_{Y_h} (1+|x|)^{-d-1},$$
for which Lemma \ref{lem:rescaled-poisson} implies
$$ |\mathcal{G}_h f(x)| \leq C  \|f\|_{Y_h} (1+|x|)^{2-d},$$
which implies
$$ (1+|x|)^{\kappa} |\mathcal{G}_h f(x)| \leq C \|f\|_{Y_h},\quad x \in \Zd_h,$$
and hence \eqref{eq:kernel_f_Xh} follows.

\medskip

Moreover, using the fact that $U(x)\asymp(1+|x|)^{2-d}$, there exists some constant $C_0>0$ such that $\frac{1}{U(x)} \leq C_0 (1+|x|)^{d-2}$, and hence
\begin{equation}\label{eq:auxiliar_inequality_fraction}
    \frac{|\phi(x)|}{U(x)} \leq C_0 (1+|x|)^{d-2} |\phi(x)| \leq C_0 \|\phi\|_{X_h},
\end{equation}
which gives \eqref{eq:relative-bound}.

\medskip

Choose
$\delta_0\le\varepsilon_0$ so that
$C_0\delta_0\le1/2$. Then $\|a\|_h\le\delta_0$ implies
$|\phi|\le U/2$, proving the inequalities \eqref{eq:comparison_U}.

\medskip

To prove the first estimate in \eqref{eq:source-norms}, notice that by Proposition \ref{prop:approximate-profile} and \eqref{eq:inequality_U_derivative} we have:
\begin{align*}
    (1+|x|)^{d+1} |E_h (x)| & \leq \frac{h^2}{12}\sum_{j=1}^d |\partial_j^4U (x)| (1+|x|)^{d+1}
       +O\bigl(h^4(1+|x|)^{-3}\bigr)\\
       & \leq \frac{h^2}{12}\sum_{j=1}^d C (1+|x|)^{-1}
       +O\bigl(h^4(1+|x|)^{-3}\bigr)\\
       & \leq Ch^2,
\end{align*}
taking the supremum for $x \in \Zd_h$ yields the first estimate. 

\medskip

The second estimate follows directly by using \eqref{eq:pointwise-remainder} and \eqref{eq:auxiliar_inequality_fraction}, since
\begin{align*}
    (1+|x|)^{d+1} |r(\phi,\varepsilon)| & \leq C\left(\frac{|\phi(x)|}{U(x)}+|\varepsilon|\right)^2 \leq C'\left( \|\phi\|_{X_h}+|\varepsilon|\right)^2 = C' \|a\|_h^2.
\end{align*}

\medskip

For the last estimate, we will write
\[
 \xi_a(x)=\left(\frac{\phi_a(x)}{U(x)},\varepsilon_a\right),
 \qquad
 \xi_b(x)=\left(\frac{\phi_b(x)}{U(x)},\varepsilon_b\right).
\]
By \eqref{eq:auxiliar_inequality_fraction} we have
\begin{equation}\label{eq:auxiliar_inequalities_brigdias}
    |\xi_a(x)|\le C\|a\|_h,\qquad
 |\xi_b(x)|\le C\|b\|_h,\qquad
 |\xi_a(x)-\xi_b(x)|\le C\|a-b\|_h.
\end{equation}

Now let $x$ be fixed, and define
$$ F_x (s,t) = [U(x)(1+s)]^{\pc-t}.$$
Notice that with this definition,  taking $\xi = (s,t)$ yields
$$DF_x(0)\xi = p_c U(x)^{p_c} s - U(x)^{p_c} \log U(x) t ,$$
and hence by taking $\xi = \xi_a$ we get,
$$ DF_x(0)\xi_a = p_c U(x)^{p_c - 1 }  \phi(x) - \varepsilon g(x),$$
and thus the definition of $r(a)$ yields
$$ r(a)(x) = F_x(\xi_a(x))-F_x(0)-DF_x(0)\xi_a(x).$$

With this, by defining $R_x(\xi) := F_x(\xi)-F_x(0)-DF_x(0)\xi$, and using $DR_x(\xi)=DF_x(\xi)-DF_x(0)$, 
we can apply the mean
value inequality to $DF_x$ along the segment from $0$ to
$\xi$. In this segment, by bounding the Hessian of $F_x$ as in equation \eqref{eq:relative-hessian} from
Appendix \ref{app:approximate-profile}, we get
\[
 |DR_x(\xi)|
 \le |\xi|\sup_{0\le t\le1}|D^2F_x(t\xi)|
 \le C\rho(x)^{-d-1}|\xi|.
\]
Applying the mean value theorem once more, between
$\xi_a(x)$ and $\xi_b(x)$, and using \eqref{eq:auxiliar_inequalities_brigdias} yields
\begin{align*}
    |r(a)(x)-r(b)(x)|
 & \le C\rho(x)^{-d-1}
       \bigl(|\xi_a(x)|+|\xi_b(x)|\bigr)
       |\xi_a(x)-\xi_b(x)|\\
       & \le C' \rho(x)^{-d-1}
       \bigl(\|a\|_h+\|b\|_h\bigr)
       \|a-b\|_h.
\end{align*}
By taking the norm $\|\cdot\|_{Y_h}$ proves the last estimate in \eqref{eq:source-norms}.
\end{proof}

The next necessary step is to study the operator $L_h$ as $h \to 0$, namely, we need some properties in relation with
$$ L_0 = -\Delta - p_c U^{p_c-1}.$$

As $h\to0$, the linearized problem leads to the
continuum linearization at $U$. The translation modes
$\partial_jU$ are odd in $x_j$, so the coordinatewise even symmetry of the corrections excludes them. Dilations of $U$ preserve this symmetry and give an even kernel function.

\begin{proposition}
\label{prop:dilation-mode}
Let $L_0=-\Delta-\pc U^{\pc-1}$ and set
\[
 U_\lambda(x)=\lambda^{\kappa/2}U(\lambda x),
 \qquad
 Z=\left.\partial_\lambda U_\lambda\right|_{\lambda=1}
   =\frac{\kappa}{2}U+x\cdot\nabla U.
\]
Then $Z$ is even in each coordinate and satisfies
\[
 L_0Z=0,\qquad Z(0)=\frac{\kappa}{2}U(0)>0.
\]
Moreover, the coefficient of the exponent variation in the
direction $Z$ is
\begin{equation}\label{eq:positive-coefficients}
 A_d:=\int_{\Rd}gZ\,dx
 =\frac{\kappa}{2(\pc+1)}\int_{\Rd}U^{\pc+1}\,dx>0.
\end{equation}
\end{proposition}

\begin{proof}
By dilation invariance of the Lane--Emden problem on $\mathbb{R}^d$, $U_\lambda$ satisfies
$-\Delta U_\lambda=U_\lambda^{\pc}$ for every $\lambda>0$.

Differentiating this equation with respect to $\lambda$ and evaluating at $\lambda=1$ gives
$-\Delta Z=\pc U^{\pc-1}Z$, hence $L_0Z=0$.
Since $U$ is radial, $Z$ is even in each coordinate.
Its value at the origin follows directly from its definition.
\medskip

To compute $A_d$, notice that $(p_c+1)\frac{\kappa}{2} = d$, hence
\[
 (p_c+1)U^{\pc}Z= dU^{{p_c+1}}+x\cdot\nabla(U^{p_c+1})=\nabla\cdot(xU^{p_c+1}).
\]
Using $g=U^{\pc}\log U$ and integrating by parts, we get
\[
 \begin{aligned}
 A_d =\frac{1}{p_c+1}\int_{\Rd}\log U\,\nabla\cdot(xU^{p_c+1})\,dx&=-\frac{1}{{p_c+1}}\int_{\Rd}U^{p_c+1}\,x\cdot\nabla\log U\,dx\\
 &=-\frac1{({p_c+1})^2}\int_{\Rd}x\cdot\nabla(U^{p_c+1})\,dx\\
& =\frac{d}{({p_c+1})^2}\int_{\Rd}U^{p_c+1}\,dx.
 \end{aligned}
\]
The boundary terms vanish since $U^{p_c+1}=O(\rho^{-2d})$ and
$|\log U|=O(1+\log\rho)$. Finally, $d/({p_c+1})^2=\kappa/(2({p_c+1}))$,
which yields \eqref{eq:positive-coefficients}.
\end{proof}

The value at the origin determines the scale of the bubble
because $U_\lambda(0)=\lambda^{\kappa/2}U(0)$. We therefore
require $(U+\phi)(0)=U(0)$, which is equivalent to $\phi(0)=0$.
If $\psi$ solves the limiting linear equation, then so does
$\psi+cZ$ because $L_0Z=0$. Among these solutions, exactly
one vanishes at the origin, corresponding to
$c=-\psi(0)/Z(0)$.
\medskip

The dilation also imposes a compatibility condition. For solutions with the decay in \eqref{eq:poisson-limit-decay},
the boundary term in Green's identity for $\psi$ and $Z$ on
$B_R$ is $O(R^{2-d})$, by the decay of both functions and
their gradients. Since $L_0Z=0$, letting $R\to\infty$ gives
$\int_{\Rd}(L_0\psi)Z\,dx=0$. Thus the equation
$L_0\psi=f-\eta g$ requires
\[
 0=\int_{\Rd}(f-\eta g)Z\,dx
   =\int_{\Rd}fZ\,dx-\eta A_d.
\]
Since $A_d>0$, this condition determines
$\eta=A_d^{-1}\int_{\Rd}fZ\,dx$.

Accordingly, given $f\in Y_h$, we take both $\psi$ and $\eta$
as unknowns in the normalized lattice problem
\begin{equation}\label{eq__e}
 L_h\psi+\eta g=f\quad\text{on }\Zd_h,\qquad
 \psi(0)=0,\qquad (\psi,\eta)\in\mathcal E_h.
\end{equation}
The scalar $\eta$ corresponds to the exponent adjustment
$\varepsilon$ in \eqref{eq:correction-equation}.
\medskip

Put $W=\pc U^{\pc-1}$, so that $L_h=-\Delta_h-W$.
The decay bounds for $W$, $g$, and $\psi\in X_h$ give
$W\psi-\eta g+f\in Y_h$.
Since $\psi$ tends to zero at infinity,
Lemma~\ref{lem:rescaled-poisson} makes
$L_h\psi+\eta g=f$ equivalent to
\[
 \psi=\Gh(W\psi-\eta g+f).
\]
We therefore define
\[
 \mathcal B_h(\psi,\eta)
 :=\bigl(\psi-\Gh(W\psi-\eta g),\,\psi(0)\bigr),
\]
so that the normalized problem \eqref{eq__e} is equivalent to
\[
 \mathcal B_h(\psi,\eta)=(\Gh f,0).
\]
The following lemma provides the uniform estimate needed
to invert this operator.

\begin{lemma}[Uniform a priori estimate]
\label{lem:linear-apriori}
For every $0<h\le1$, the operator
$\mathcal B_h:\mathcal E_h\to\mathcal E_h$ is bounded
and linear. Moreover, there exist $h_0\in(0,1]$ and $c>0$
such that
\begin{equation}\label{eq:lower-bound-B}
 \|\mathcal B_ha\|_h\ge c\|a\|_h,
 \qquad a\in\mathcal E_h,\ 0<h\le h_0.
\end{equation}
\end{lemma}

\begin{proof}
$\mathcal B_h$ is linear by definition. To prove that it is bounded, by Proposition~\ref{prop:weighted-estimates}, we have
\begin{equation}\label{eq:green-bound}
 \|\Gh f\|_{X_h}\le C\|f\|_{Y_h}.
\end{equation}
Since
\[
 |W\psi|\le C\rho^{-d-2}\|\psi\|_{X_h},
 \qquad |g|\le C\rho^{-d-1},
\]
the function $W\psi-\eta g$ belongs to $Y_h$.
The same bounds for $W\psi$ and $g$, together with
\eqref{eq:green-bound}, show that $\mathcal B_h$ is
bounded. Indeed,
\[
 \|\mathcal B_h(\psi,\eta)\|_h
 \le 2\|\psi\|_{X_h}
       +C\|W\psi-\eta g\|_{Y_h}
 \le C\bigl(\|\psi\|_{X_h}+|\eta|\bigr).
\]
\medskip

To prove \eqref{eq:lower-bound-B}, we need an estimate for $\|\mathcal G_h (W\psi)\|_{X_h}$. For $R\ge1$, using $|W|\le C\rho^{-4}$ and
$|\psi|\le\rho^{-\kappa}\|\psi\|_{X_h}$, we get

\[
 \begin{aligned}
 \|W\psi\mathbf1_{B_R}\|_{Y_h}
 &\le C_R\sup_{\Zd_h\cap B_R}|\psi|,\\
 \|W\psi\mathbf1_{\Zd_h\setminus B_R}\|_{Y_h}
 &\le C\sup_{|x|\ge R}\rho(x)^{-1}\|\psi\|_{X_h}
 \le CR^{-1}\|\psi\|_{X_h},
 \end{aligned}
\]
where we used $d+1-4-\kappa=-1$.
Applying \eqref{eq:green-bound} to both
$W\psi\mathbf1_{B_R}$ and
$W\psi\mathbf1_{\Zd_h\setminus B_R}$ and adding
the estimates gives
\begin{equation}\label{eq:linear-tail}
 \|\Gh(W\psi)\|_{X_h}
 \le C_R\sup_{\Zd_h\cap B_R}|\psi|
       +CR^{-1}\|\psi\|_{X_h},
\end{equation}
with constants independent of $h$.
\medskip

Now  suppose by contradiction that \eqref{eq:lower-bound-B} fails. For each $k$,
we can choose $0<h_k\le k^{-1}$ and normalize
$a_k=(\psi_k,\eta_k)\in\mathcal E_{h_k}$ so that
\[
 \|\psi_k\|_{X_{h_k}}+|\eta_k|=1,\qquad
 \mathcal B_{h_k}a_k=(e_k,b_k),\qquad
 \|e_k\|_{X_{h_k}}+|b_k|\le k^{-1}.
\]
Set $f_k:=W\psi_k-\eta_k g$ and write
\[
 v_k:=\psi_k-e_k=\mathcal G_{h_k}f_k.
\]
The normalization gives $|\psi_k(x)|\le\rho(x)^{-\kappa}$
and $|\eta_k|\le1$. Since $|W|\le C\rho^{-4}$ and
$|g|\le C\rho^{-d-1}$, we have
\[
 |f_k(x)|\le C\rho(x)^{-d-2}+C\rho(x)^{-d-1}
 \le C\rho(x)^{-d-1}.
\]
Thus $\|f_k\|_{Y_{h_k}}\le C$ uniformly in $k$.
\medskip

Since $v_k=\mathcal G_{h_k}f_k$ by definition solve $-\Delta_{h_k}v_k=f_k$, and also decay at infinity with the decay of $f_k$ shown before, by
Lemma \ref{lem:poisson-compactness} we can conclude that there exists a subsequence of
$I_{h_k}v_k$ that converges locally uniformly to $\psi$, which
satisfies \eqref{eq:poisson-limit-decay}. Also since $\eta_k$ is bounded in $\mathbb{R}$, passing to a further
subsequence we may assume $\eta_k\to\eta$.
\medskip

Since $\|e_k\|_{X_{h_k}}\to0$, the functions
$\psi_k=v_k+e_k$ converge locally uniformly
to $\psi$ on $\Zd_{h_k}$. In particular, $\psi$ is even in each coordinate
and $\psi(0)=\lim_k b_k=0$.

\medskip

Since $f_k=W\psi_k-\eta_k g$ converges locally uniformly to $W\psi-\eta g$ on $\Zd_{h_k}$, Lemma \ref{lem:poisson-compactness} also yields
$$ -\Delta \psi = W\psi-\eta g,$$
in the distributional sense, which is, by the definition of $L_0$, equivalent to
$$ L_0\psi+\eta g = 0.$$

Interior elliptic regularity gives $\psi\in C^2(\Rd)$.
By continuity, the gradient bound in
\eqref{eq:poisson-limit-decay} holds on $\partial B_R$.
\medskip

Since $L_0Z=0$, Green's identity on $B_R$ gives
\[
 \eta\int_{B_R}gZ\,dx
 =\int_{\partial B_R}
       \bigl(Z\partial_\nu\psi-\psi\partial_\nu Z\bigr)\,dS.
\]
The decay of $\psi$, $Z$, and their gradients gives
$O(R^{2-d})$ for the boundary integral, hence by letting $R\to\infty$
yields $\eta A_d=0$. Since $A_d>0$ by
Proposition \ref{prop:dilation-mode}, we have $\eta=0$.
\medskip

Hence, by the definition of $L_0$ and $W$, $\psi$ is a solution of
\[
 -\Delta\psi-\frac{d(d+2)}{(1+|x|^2)^2}\psi=0
 \quad\text{in }\Rd.
\]
Since $\psi(x)\to0$ as $|x|\to\infty$, the classification
in Chen and Lin~\cite[Lemma~2.4]{ChenLin1998} gives
\begin{equation}\label{eq:representation_psi}
    \psi=b_0Z+\sum_{j=1}^d b_j\partial_jU
\end{equation}
for some constants $b_0,b_1,\ldots,b_d$. Since $\psi$ and $Z$ are even in each coordinate, then $\partial_j U$ is odd in $x_j$ for every $j$, and hence $b_j = 0 $ for every $j \geq 1$, (otherwise, by \eqref{eq:representation_psi}, $\psi$ would be a function that is not even for every coordinate). Finally, using $\psi(0)=b_0Z(0)=0$ and $Z(0)>0$, it follows that $b_0=0$, hence $\psi\equiv0$.
\medskip

From $\psi_k=e_k+\mathcal G_{h_k}(W\psi_k-\eta_k g)$,
estimates \eqref{eq:green-bound} and \eqref{eq:linear-tail}
give, for every $R\ge1$,
\[
 \|\psi_k\|_{X_{h_k}}
 \le \|e_k\|_{X_{h_k}}+C_R\sup_{\Zd_{h_k}\cap B_R}|\psi_k|
      +CR^{-1}+C|\eta_k|,
\]
where we used $\|\psi_k\|_{X_{h_k}}\le1$.
For a fixed $R$, the local convergence to $\psi=0$ and the
vanishing of $e_k$ and $\eta_k$ give
$\limsup_{k\to\infty}\|\psi_k\|_{X_{h_k}}\le C/R$.
Letting $R\to\infty$ yields $\|\psi_k\|_{X_{h_k}}\to0$.
Together with $\eta_k\to0$, this contradicts
$\|a_k\|_{h_k}=1$ and proves \eqref{eq:lower-bound-B}.
\end{proof}

To obtain existence for \eqref{eq__e}, we combine
\eqref{eq:lower-bound-B} with the Fredholm alternative.
We show below that $\mathcal B_h$ is a compact perturbation
of the identity for each fixed $h$. Its injectivity for
small $h$ then yields invertibility. The same lower bound,
together with \eqref{eq:green-bound}, gives a uniform
estimate for the solution operator.

\begin{lemma}[Uniform solvability]
\label{lem:uniform-linearization}
There exist $h_0\in(0,1]$ and $C>0$ such that, for every
$0<h\le h_0$ and $f\in Y_h$, there is a unique
$(\psi,\eta)\in\mathcal E_h$ satisfying
\[
 L_h\psi+\eta g=f\quad\text{on }\Zd_h,
 \qquad \psi(0)=0.
\]
Writing $\mathcal T_hf=(\psi,\eta)$, the solution operator
is linear and satisfies
\begin{equation}\label{eq:uniform-inverse}
 \|\mathcal T_hf\|_h\le C\|f\|_{Y_h}.
\end{equation}
\end{lemma}

\begin{proof}
Fix $0<h\le h_0$, with $h_0$ as in
Lemma~\ref{lem:linear-apriori}.
We first show that $\mathcal B_h$ is a compact perturbation
of the identity. Consider
\[
 T_h\psi:=\Gh(W\psi),\qquad
 T_{h,R}\psi:=\Gh(W\psi\mathbf1_{B_R}).
\]
For fixed $h$, each $T_{h,R}$ has finite rank, since its
source depends on only finitely many lattice values.
Applying \eqref{eq:linear-tail} to
$\psi\mathbf1_{\Zd_h\setminus B_R}$ gives
\[
 \|T_h-T_{h,R}\|_{\mathcal L(X_h)}
 \le C/R\longrightarrow0.
\]
Hence $T_h$ is compact.
The remaining terms in
\[
 \mathcal K_h(\psi,\eta)
 :=\bigl(\Gh(W\psi-\eta g),\,\eta-\psi(0)\bigr)
\]
have finite-dimensional ranges.
Consequently, $\mathcal K_h$ is compact and
$\mathcal B_h=I-\mathcal K_h$ is Fredholm of index zero.
\medskip

Lemma~\ref{lem:linear-apriori} gives injectivity.
The Fredholm alternative therefore yields invertibility,
and \eqref{eq:lower-bound-B} gives
\[
 \|\mathcal B_h^{-1}\|_{\mathcal L(\mathcal E_h)}
 \le c^{-1}.
\]
Thus
\[
 \mathcal T_hf:=\mathcal B_h^{-1}(\Gh f,0)
\]
is the unique solution of the normalized problem.
It depends linearly on $f$, and
\[
 \|\mathcal T_hf\|_h
 \le c^{-1}\|\Gh f\|_{X_h}
 \le C\|f\|_{Y_h}.
\]
This proves \eqref{eq:uniform-inverse}.
\end{proof}

\subsection{Construction of the solution}

Before proving the second part of the main theorem, we will need to establish some properties of the parameter $\varepsilon_h$.

\begin{proposition}[Properties of the exponent $\varepsilon_h$]
\label{prop:exponent-correction}
Fix $M>0$. Suppose $(\phi_h,\varepsilon_h)$ solves
\eqref{eq:correction-equation} with $\phi_h(0)=0$ and
\[
\|\phi_h\|_{X_h}+|\varepsilon_h|\le Mh^2
\]
for all sufficiently small $h>0$.
Then the following statements hold:
\begin{enumerate}
    \item The map $h\mapsto\varepsilon_h$ is continuous
    for sufficiently small $h>0$ and extends
    continuously to $h=0$ by setting $\varepsilon_0=0$.

    \item As $h\to0^+$,
    \begin{equation}\label{eq:scalar-balance}
    \frac{\varepsilon_h}{h^2}\longrightarrow
    t_*:= \frac{d^2}{4(d-2)(d+1)}>0.
    \end{equation}
    In particular, $\varepsilon_h>0$ for
    sufficiently small $h$.
\end{enumerate}
\end{proposition}

\begin{proof}
We first prove (i). Notice that solutions satisfying
the bound in the hypothesis are unique for sufficiently
small $h$. Indeed, if $a_h$ and $b_h$ are two such
solutions, then by \eqref{eq:uniform-inverse} and
\eqref{eq:source-norms}, we have
\[
\begin{aligned}
\|a_h-b_h\|_h
&\le C\|r(a_h)-r(b_h)\|_{Y_h}\\
&\le C(\|a_h\|_h+\|b_h\|_h)
\|a_h-b_h\|_h\\
&\le 2CMh^2\|a_h-b_h\|_h.
\end{aligned}
\]
Since $2CMh^2<1$ for sufficiently small $h$,
we conclude that $a_h=b_h$.

\medskip

Now, let $h_k\to h_*>0$, with $h_*$ sufficiently
small. Since
\[
\|(\phi_{h_k},\varepsilon_{h_k})\|_{h_k}
\le Mh_k^2,
\]
both $(\varepsilon_{h_k})_k$ and
$(\phi_{h_k}(h_kn))_k$ are bounded for each
$n\in\Zd$. Hence, by a diagonal argument,
every subsequence admits a further subsequence
such that
\[
\varepsilon_{h_k}\to\varepsilon_*,
\qquad
\phi_{h_k}(h_kn)\to\phi_*(h_*n),
\qquad n\in\Zd.
\]
Passing to the limit in
\[
(1+h_k|n|)^\kappa|\phi_{h_k}(h_kn)|
+|\varepsilon_{h_k}|\le Mh_k^2
\]
and taking the supremum over $n\in\Zd$, we obtain
\[
\|(\phi_*,\varepsilon_*)\|_{h_*}\le Mh_*^2.
\]

Moreover, evaluating \eqref{eq:correction-equation}
at $x=h_kn$ and letting $k\to\infty$,
the continuity of the coefficients and the
pointwise convergence imply that
$(\phi_*,\varepsilon_*)$ solves
\eqref{eq:correction-equation} on $\Zd_{h_*}$,
with $\phi_*(0)=0$.

By the uniqueness established above,
\[
(\phi_*,\varepsilon_*)
=(\phi_{h_*},\varepsilon_{h_*}).
\]
Since every subsequence admits a further
subsequence with this limit, we conclude that
$\varepsilon_{h_k}\to\varepsilon_{h_*}$.
Thus $h\mapsto\varepsilon_h$ is continuous
for sufficiently small $h>0$.

Finally, since $|\varepsilon_h|\le Mh^2$,
we have $\varepsilon_h\to0$ as $h\to0^+$.
Therefore, defining $\varepsilon_0=0$
gives a continuous extension to $h=0$.

\medskip

We now prove (ii). Let $(\phi_h,\varepsilon_h) $ be a solution of \eqref{eq:correction-equation}, then by \eqref{eq:consistency} and \eqref{eq:pointwise-remainder}, we can conclude that
$$ L_h \phi_h + \varepsilon_h g= \frac{h^2}{12} \sum_{j=1}^{d} \partial_j^4 U + O(h^4 \rho(x)^{-d-1}),$$
and hence, by defining $F_0 := \frac{1}{12} \sum_{j=1}^d \partial_j^4 U$, dividing by $h^2$ and expanding $L_h$ we get
$$-\Delta_h (h^{-2}\phi_h) = F_0 + h^{-2} p_c U^{p_c-1}\phi_{h} - h^{-2}\varepsilon_h g  + O(h^2 \rho(x)^{-d-1}).$$
By the inequality on the hypotheses, we can conclude that
$$ |h^{-2} \phi_h (x)| \leq M \rho(x)^{-\kappa}, \qquad |h^{-2}\varepsilon_h| \leq M ,$$
and furthermore, notice that by defining
$$ f_h := F_0 + h^{-2} p_c U^{p_c-1}\phi_{h} - h^{-2}\varepsilon_h g  + O(h^2 \rho(x)^{-d-1}),$$
then $-\Delta_h (h^{-2} \phi_h) = f_h$. Furthermore, since
$|F_0|\le C\rho^{-\kappa-4}=C\rho^{-d-2}$,
together with the bounds on $W$, $g$, $h^{-2}\phi_h$,
and $h^{-2}\varepsilon_h$,
this yields
\[
 |f_h|
 \le C(M+1)\rho^{-d-2}
       +CM\rho^{-d-1}
       +C_Mh^2\rho^{-d-1}
 \le C_M\rho^{-d-1},
\]
since $h\le1$ and $\rho\ge1$.
Hence $\|f_h\|_{Y_h}\le C_M$, uniformly in $h$.

\medskip

Since $h^{-2} \varepsilon_h$ is bounded, there exists a subsequence, which we will denote the same, such that $h^{-2} \varepsilon_h \to t$ for some $t$.

By Lemma \ref{lem:poisson-compactness}, we can conclude by the properties mentioned above that $I_h (h^{-2} \phi_h) \to \psi $ locally uniformly to some function $\psi$ which satisfies \eqref{eq:poisson-limit-decay}. Along this subsequence, $f_h$ converges locally uniformly to $W\psi-t g+F_0$ on $\Zd_h$, hence Lemma \ref{lem:poisson-compactness} gives $L_0\psi+tg=F_0$ in the distributional sense, and elliptic regularity gives $\psi\in C^2(\Rd)$.

\medskip

Multiplying $L_0\psi+tg=F_0$ by $Z$ and integrating
by parts, we obtain
\[
 \int_{\Rd}F_0Z\,dx
 =\int_{\Rd}\psi L_0Z\,dx+t\int_{\Rd}gZ\,dx
 =tA_d,
\]
because $L_0Z=0$.
\medskip

To compute the integral, put $w_j=\partial_{jj}U$.
From the definition of $Z$,
\[
 \partial_{jj}Z
 =\left(\frac{\kappa}{2}+2\right)w_j
       +x\cdot\nabla w_j.
\]
Integrating by parts gives
\[
 \begin{aligned}
 \int_{\Rd}\partial_j^4U\,Z\,dx
 &=\int_{\Rd}w_j\,\partial_{jj}Z\,dx\\
 &=\left(\frac{\kappa}{2}+2\right)
       \int_{\Rd}w_j^2\,dx
       +\frac12\int_{\Rd}x\cdot\nabla(w_j^2)\,dx\\
 &=\left(\frac{\kappa}{2}+2-\frac d2\right)
       \int_{\Rd}w_j^2\,dx
 =\int_{\Rd}w_j^2\,dx,
 \end{aligned}
\]
where we used $\kappa=d-2$. Hence we can conclude that
\[
    \frac{\varepsilon_h}{h^2} \to t=\frac1{12A_d}\sum_{j=1}^d
       \int_{\Rd}(\partial_{jj}U)^2\,dx>0,
\]
since $A_d>0$ and $\partial_{jj}U(0)=-\kappa U(0)\ne0$.
\medskip

The same argument applies to every convergent subsequence
of $h^{-2}\varepsilon_h$. All such limits therefore coincide with this value, which proves \eqref{eq:scalar-balance}.

\medskip

Finally, setting $F(x)=1+|x|^2$, we have
\[
 \partial_{jj}U=\kappa U(0)F^{-d/2}
 \left(d\frac{x_j^2}{F}-1\right).
\]
Integrating by parts, we obtain
\[
 \int_{\Rd}\frac{x_j^2}{F^{d+1}}\,dx
 =\frac{1}{2d}\int_{\Rd}F^{-d}\,dx,
 \qquad
 \int_{\Rd}\frac{x_j^4}{F^{d+2}}\,dx
 =\frac{3}{4d(d+1)}\int_{\Rd}F^{-d}\,dx.
\]
Consequently,
\[
 \sum_{j=1}^d\int_{\Rd}(\partial_{jj}U)^2\,dx
 =\frac{3d^2\kappa^2U(0)^2}{4(d+1)}
 \int_{\Rd}F^{-d}\,dx.
\]
Since, by \eqref{eq:positive-coefficients},
\[
 A_d=\frac{\kappa^3U(0)^2}{4}\int_{\Rd}F^{-d}\,dx,
\]
we conclude that
\[
 t_*=\frac{1}{12A_d}\sum_{j=1}^d
 \int_{\Rd}(\partial_{jj}U)^2\,dx
 =\frac{d^2}{4(d-2)(d+1)},
\]
as claimed.
\end{proof}

\medskip

With this, we can finally prove the last part of Theorem \ref{thm:main}.

\medskip

\begin{proof}[Proof of Theorem \ref{thm:main} (2)]
By Lemma \ref{lem:uniform-linearization}, problem \eqref{eq:correction-equation} with $\phi(0)=0$
is equivalent to
\begin{equation}\label{eq:implicit-contraction}
 a=\mathcal T_h(-E_h+r(a))=:  \mathcal S_h(a).
\end{equation}
Choose $\delta\in(0,\delta_0]$ sufficiently small such that $C \delta < \frac{1}{4}$ with $C$ is the constant that appears by combining \eqref{eq:uniform-inverse} and \eqref{eq:source-norms}. Then, for $\|a\|_h,\|b\|_h\le\delta$, we get
\begin{align*}
    \|\mathcal S_h(a)-\mathcal S_h(b)\|_h
 & \le \|  \mathcal T_h (r(a) - r(b))\|_h\\
 & \leq C (\|a\|_h + \|b\|_h) \|a-b\|_h,\\
 & \leq \frac{1}{2} \|a-b\|_h.
\end{align*}
Thus $S_h$ is a contracting mapping in the ball of radius $\delta$, $B_\delta \subset \mathcal E_h$, furthermore, notice that by \eqref{eq:uniform-inverse}, \eqref{eq:source-norms}, and the condition over $\delta$, we also get
\begin{align*}
    \|\mathcal S_h(a)\|_h & \leq C \| -E_h + r(a)\|_{Y_h}\\
    & \leq Ch^2 + C\|a\|^2_h\\
    & \leq Ch^2 + C\delta^2 \leq Ch^2  +  \frac{\delta}{4}.
\end{align*}
Hence if we assume that $h$ sufficiently small such that $Ch^2 \leq \frac{\delta}{2}$, we can conclude that $\mathcal S_h$ maps the closed ball $B_\delta$ into itself. 

By Banach's fixed point theorem applied to $\mathcal S_h |_{B_\delta}$, there exists a unique fixed point $a_h=(\phi_h,\varepsilon_h) \in B_\delta \subset \mathcal E_h$. 

\medskip

Notice that for this solution, we have
$$ \|a_h\|_h = \|\mathcal S_h(a_h)\|_h \leq Ch^2 + C\delta \|a_h\|_h \leq Ch^2 + \frac{1}{2} \|a_h\|_h,$$
and thus, since $a_h = (\phi_h,\varepsilon_h)$, then
\begin{equation}\label{eq:correction-size}
     \|\phi_h\|_{X_h}+|\varepsilon_h| =: \|a_h\|_h \leq 2Ch^2.
\end{equation}
By the definition of $\mathcal T_h$, $(\phi_h,\varepsilon_h)$ solves
\eqref{eq:correction-equation} with $\phi_h(0)=0$, and also verifies \eqref{eq:correction-size}, hence we can apply
Proposition \ref{prop:exponent-correction} to conclude
that $h\mapsto\varepsilon_h$ is continuous and
$\varepsilon_h>0$ for sufficiently small $h$.

\medskip

Choose $H>0$ sufficiently small so that the preceding
construction is valid for $0<h\le H$ and, by
\eqref{eq:scalar-balance},
\[
 \varepsilon_h\ge\frac{t_*}{2}h^2,\qquad 0<h\le H.
\]
Set $\varepsilon_d=\varepsilon_H>0$.
Since $h\mapsto\varepsilon_h$ is continuous and
$\varepsilon_h\to0$ as $h\to0^+$, for every
$\varepsilon\in(0,\varepsilon_d]$ there exists
$h\in(0,H]$ such that $\varepsilon_h=\varepsilon$. Therefore, for $p=\pc-\varepsilon$, the comparison
\[
\frac12 U\le U+\phi_h\le\frac32 U,
\]
the exact scaling \eqref{eq:exact-scaling}, and the relation \eqref{eq:discrete_relation} give a positive solution
\[
u(n)=h^{2/(p-1)}
\bigl(U(hn)+\phi_h(hn)\bigr)
\]
of \eqref{eq:problem}.
For this fixed $h$, the comparison with $U$ gives that the positive solution $u$ is also a \textit{fast--decaying} solution.

\medskip

Finally, since
\[
 \pc-p=\varepsilon_h\ge\frac{t_*}{2}h^2,
\]
we have $h\to0^+$ as $p\to\pc^-$. Moreover, by
\eqref{eq:scalar-balance},
\[
 h^2\sim\frac{\pc-p}{t_*}.
\]
Since $\phi_h(0)=0$, denoting the constructed solution
by $u_p$, we obtain
\[
 u_p(0)=h^{2/(p-1)}U(0).
\]
As $\pc-p=O(h^2)$, we have
\[
 \frac{2}{p-1}=\frac{d-2}{2}+O(h^2),
\]
and, using $h^2\log h\to0$, it follows that
\[
 h^{2/(p-1)}\sim h^{(d-2)/2}.
\]
Consequently,
\[
 u_p(0)\sim
 U(0)\left(\frac{\pc-p}{t_*}\right)^{\frac{d-2}{4}}
 =
 \left(\frac{4(d-2)^2(d+1)}{d}(\pc-p)\right)^{\frac{d-2}{4}}.
\]
Furthermore, by \eqref{eq:correction-size} and the
fact that $U$ attains its maximum at the origin,
\[
 U(0)\le
 \sup_{x\in\Zd_h}(U(x)+\phi_h(x))
 \le U(0)+O(h^2).
\]
Hence $\|u_p\|_\infty\sim u_p(0)$, which proves
\eqref{eq:amplitude-asymptotics} and completes the proof.

\end{proof}

\bigskip

\appendix

\section{Proof of Lemma \ref{lem:rescaled-poisson}} \label{appendix_1}

\begin{proof}
By the definitions of $G_\lambda$ and $-\Delta_\lambda$,
\[
 \begin{aligned}
 (-\Delta_\lambda G_\lambda)(\lambda n) =\lambda^{-2}\lambda^{2-d}
       (-\DeltaZ\Phi)(n)=\lambda^{-d}\delta_0(n).
 \end{aligned}
\]
hence, by the uniqueness of $\Phi$ in Lemma \ref{lem:green-estimates}, we can conclude that $G_\lambda$ must be the unique solution for \eqref{new_problem}. Moreover, since
$1+|n|=\lambda^{-1}(\lambda+|\lambda n|)$,
the estimates in \eqref{eq:basic-green} imply
\begin{equation}\label{eq:rescaled-green-estimates}
 G_\lambda(z)\asymp(\lambda+|z|)^{2-d},\qquad
 \frac{|G_\lambda(z+\lambda e_j)-G_\lambda(z)|}{\lambda}
 \le C(\lambda+|z|)^{1-d},
 \qquad z\in\Zd_\lambda.
\end{equation}
\medskip

To prove convergence of the potential, and to estimate its
decay, we will prove the following two bounds:
\begin{equation}\label{eq:lattice-sums}
 \begin{aligned}
 \lambda^d\sum_{\substack{z\in\Zd_\lambda\\|z|\le s}}
       (\lambda+|z|)^{-a}
 &\le C_{d,a}s^{d-a},
 &&0\le a<d,\ s\ge1,\\
 \lambda^d\sum_{\substack{y\in\Zd_\lambda\\|y|>s}}
       (1+|y|)^{-d-1}
 &\le \frac{C_d}{1+s},
 &&s\ge0.
 \end{aligned}
\end{equation}

For this, let
\[
 N_\lambda(t)
 :=\#\{z\in\Zd_\lambda:|z|\le t\}.
\]
If $z=\lambda n$ is such that $|z| \leq t$, then $|n| \leq \frac{t}{\lambda }$, and hence each coordinate
of $n$ has absolute value at most $\lfloor t/\lambda\rfloor$, which implies
$$ N_\lambda(t) \le(2\lfloor t/\lambda\rfloor+1)^d, $$
and hence
\[
 \lambda^dN_\lambda(t)
 \le(2t+\lambda)^d
 \le3^dt^d,
 \qquad t\ge\lambda.
\]

We will begin by proving the first inequality in \eqref{eq:lattice-sums}. Since the sum is over $|z|\le s$, we will choose $J\ge0$ such that
$2^J\lambda\le s<2^{J+1}\lambda$, and define
\[
 \begin{aligned}
 A_{-1}&=\{z\in\Zd_\lambda:|z|\le\lambda\},\\
 A_j&=\{z\in\Zd_\lambda:
          2^j\lambda<|z|\le2^{j+1}\lambda\},
 \qquad 0\le j\le J.
 \end{aligned}
\]
Notice that $ \{z \in \Zd_\lambda : |z|\leq s\} \subseteq \bigcup_{j=-1}^{J} A_j $.
\medskip

On $A_{-1}$ we use
$(\lambda+|z|)^{-a}\le\lambda^{-a}$, which gives
\[
 \lambda^d\sum_{A_{-1}}(\lambda+|z|)^{-a}
 \le\lambda^{d-a}N_\lambda(\lambda)
 \le C_d\lambda^{d-a}.
\]
On $A_j$, we have
$(\lambda+|z|)^{-a}\le(2^j\lambda)^{-a}$. Therefore,
\[
 \begin{aligned}
 \lambda^d\sum_{A_j}
       (\lambda+|z|)^{-a}
 \le(2^j\lambda)^{-a}
       \lambda^dN_\lambda(2^{j+1}\lambda)\le C_d \lambda^{d-a} 2^{j(d-a)}.
 \end{aligned}
\]
Adding these bounds and using $d-a>0$, we obtain
\[
 \begin{aligned}
 \lambda^d\sum_{|z|\le s}(\lambda+|z|)^{-a}
 &\le \lambda^d\sum_{A_{-1}}(\lambda+|z|)^{-a} + \lambda^d \sum_{j=0}^{J}\sum_{A_j}
       (\lambda+|z|)^{-a}\\
 &\le C_d\lambda^{d-a}
       \left(1+\sum_{j=0}^J2^{j(d-a)}\right)\\
 &=C_d\lambda^{d-a}
       \left(1+\frac{2^{(J+1)(d-a)}-1}{2^{d-a}-1}\right)\\
 &\le C_{d,a}(2^J\lambda)^{d-a}
 \le C_{d,a}s^{d-a}.
 \end{aligned}
\]
This proves the first inequality in \eqref{eq:lattice-sums}.
\medskip

For the second inequality, suppose first that $s\ge1$.
We separate the points with $|y|>s$ into the set
\[
 C_m(s)
 :=\{y\in\Zd_\lambda:
           2^ms<|y|\le2^{m+1}s\},
 \qquad m=0,1,\ldots.
\]
Then we can conclude that
\[
 \begin{aligned}
 \lambda^d\sum_{|y|>s}(1+|y|)^{-d-1}
 &\le \lambda^{d}\sum_{m=0}^\infty 
       \sum_{y \in C_m(s)} (1+|y|)^{-d-1} \\
 & \le \lambda^{d} \sum_{m=0}^\infty 
       \sum_{y \in C_m(s)} (2^{m}s)^{-d-1}\\
 &\le\sum_{m=0}^\infty 
       (2^ms)^{-d-1}\lambda^dN_\lambda(2^{m+1}s)\le\frac{C_d}{s}\sum_{m=0}^\infty2^{-m}
 \le\frac{4 C_d}{1+s}.
 \end{aligned}
\]

In the case $0\le s<1$, notice that $ \{ |y| > s\} \subseteq \{0\leq |y| \leq  1\} \cup \{|y| >1\}$, then 
\[
 \begin{aligned}
 \lambda^d\sum_{|y|>s}(1+|y|)^{-d-1}
 &\le\lambda^d \sum_{|y| \leq 1}(1+|y|)^{-d-1} 
       +\lambda^d\sum_{|y|>1}(1+|y|)^{-d-1}\\
 &\le\lambda^d N_\lambda (1)  +\lambda^d\sum_{|y|> 1}(1+|y|)^{-d-1}\\
 &\le \frac{C_d}{1+s},
 \end{aligned}
\]
where we used $1+s\le2$ and the case $s\geq1$. Taking $s=0$ and adding the contribution
at the origin yields
\[
 \lambda^d\sum_{y\in\Zd_\lambda}(1+|y|)^{-d-1}
 \le C_d.
\]
In particular, the hypothesis on $f$ implies
\[
 \lambda^d\sum_{y\in\Zd_\lambda}|f(y)|\le C_dM.
\]

The same decompositions used in \eqref{eq:lattice-sums} apply to any exponent
$\gamma>d$. Hence we can deduce the following inequalities that we will
later use:
\begin{equation}\label{eq:weighted-lattice-tail}
 \begin{aligned}
 \lambda^d\sum_{|y|>R}(1+|y|)^{-\gamma}
 &\le C_d\sum_{m=0}^\infty(2^mR)^{d-\gamma}
 =\frac{C_dR^{d-\gamma}}{1-2^{d-\gamma}},\\
 \lambda^d\sum_y(1+|y|)^{-\gamma}
 &\le C_{d,\gamma},
 \qquad R\ge1,\quad 0<\lambda\le1.
 \end{aligned}
\end{equation}

\medskip

We will now show the estimates for $w = \mathcal G_\lambda f$. Fix $x\in\Zd_\lambda$ with $|x|\geq2$ and define
\[
 \begin{aligned}
 \Omega_1(x)
 &=\left\{y\in\Zd_\lambda:|y|\le \frac{|x|}{2}\right\},\\
 \Omega_2(x)
 &=\left\{y\in\Zd_\lambda:
          |y|>\frac{|x|}{2},\ |x-y|\le \frac{|x|}{2}\right\},\\
 \Omega_3(x)
 &=\left\{y\in\Zd_\lambda:
          |y|>\frac{|x|}{2},\ |x-y|>\frac{|x|}{2}\right\}.
 \end{aligned}
\]

These sets are disjoint and cover $\Zd_\lambda$, and we choose them since by the definition of $\mathcal G_\lambda$ we have to evaluate in $x-y$ and in $y$, for $x,y \in \Zd_\lambda$.
\medskip

Let
\[
 P_i
 :=\lambda^d\sum_{y\in\Omega_i(x)}
       G_\lambda(x-y)|f(y)|,
\]
and recall that, by the definition of $G_\lambda$ and \eqref{eq:rescaled-green-estimates}
\[
 0 \leq G_\lambda(x-y)\le C(\lambda+|x-y|)^{2-d}.
\]

On $\Omega_1(x)$, the triangle inequality gives
$|x-y|\ge |x|/2$, thus
\[
 P_1 \leq \lambda^{d} \sum_{|y|\leq \frac{|x|}{2}} C(\lambda +|x|)^{2-d} |f(y)|  
 \le C|x|^{2-d}\lambda^d\sum_y|f(y)|
 \le CM|x|^{2-d}.
\]
On $\Omega_2(x)$, the hypothesis on $f$ gives
$|f(y)|\le CM|x|^{-d-1}$. Using the first inequality in \eqref{eq:lattice-sums}, we obtain
\[
 \begin{aligned}
 P_2
 &\le CM|x|^{-d-1}\lambda^d
       \sum_{|x-y|\le |x|/2}(\lambda+|x-y|)^{2-d}\le CM|x|^{-d-1}|x|^2
 =CM|x|^{1-d}.
 \end{aligned}
\]
Finally, on $\Omega_3(x)$ we have $G_\lambda (x-y) \leq C |x|^{2-d}$, thus by the second inequality in \eqref{eq:lattice-sums}
\[
 \begin{aligned}
 P_3
 &\le C|x|^{2-d}M\lambda^d
       \sum_{|y|>|x|/2}(1+|y|)^{-d-1}\le CM|x|^{2-d}|x|^{-1}
 =CM|x|^{1-d}.
 \end{aligned}
\]
Therefore we can conclude that
\[
 |w(x)|
 \le P_1+P_2+P_3
 \le CM|x|^{2-d},
\]
and since $1+|x| <2|x|$ implies $|x|^{2-d} < 2^{d-2} (1+|x|)^{2-d}$, we get (by redefining the constant $C$),
$$ |w(x)| \leq CM(1+|x|)^{2-d}.$$
\medskip

For the inequality with the difference $w(x+\lambda e_j) - w(x)$, let $x = \lambda n$ for some $n \in \Zd$ (and auxiliary $y = \lambda m $ for some $m \in \Zd$); then, by \eqref{eq:basic-green}, we can conclude that
\begin{align*}
    \frac{|w(x+\lambda e_j) - w(x)|}{\lambda} & \leq   \lambda^{d-1} \sum_{y \in \Zd_\lambda} |G_\lambda(x-y+\lambda e_j) - G_\lambda(x-y)| |f(y)|\\
    & = \lambda^{d-1} \lambda^{2-d} \sum_{m \in \Zd} |\Phi\left( n-m+e_j\right) - \Phi(n-m)| |f(\lambda m )|\\
    & \leq \lambda \sum_{m\in \Zd} C(1+|n-m|)^{1-d} |f(\lambda m)|\\
    & =  \lambda^d \sum_{y \in \Zd_\lambda} C(\lambda+|x-y|)^{1-d} |f(y)|.
\end{align*}

Hence we will use the second inequality in \eqref{eq:rescaled-green-estimates} and the same three sets $\Omega_i(x)$, together with
\[
 D_i
 :=\lambda^d\sum_{y\in\Omega_i(x)}
       (\lambda+|x-y|)^{1-d}|f(y)|.
\]
Notice that $D_i$ only differs with $P_i$ on the power $2-d$, which now is $1-d$, hence the same estimates can be applied under the same arguments, thus concluding that
\[
D_1
 \le CM|x|^{1-d}, \quad 
 D_2 \leq CM|x|^{-d},\quad 
 D_3 \leq CM|x|^{-d}.
\]
Consequently,
\[
 \frac{|w(x+\lambda e_j)-w(x)|}{\lambda}
 \le C(D_1+D_2+D_3)
 \le CM|x|^{1-d},
\]
and again, since $1+|x| < 2|x|$, we can conclude
$$ \frac{|w(x+\lambda e_j)-w(x)|}{\lambda} \leq CM (1+|x|)^{1-d}.$$
\medskip

It remains to verify the case $|x|<2$.
For either $a=d-2$ or $a=d-1$, since $|f(y)| \leq M$ for every $y \in \Zd_\lambda$, that $(\lambda + |x-y|)^{-a} \leq (\lambda +1)^{-a}  \leq 1$ if $|x-y|>1$, and taking $z = x-y$, we can conclude that
\[
 \begin{aligned}
 \lambda^d\sum_{y \in \Zd_\lambda}
       (\lambda+|x-y|)^{-a}|f(y)|
       & = \lambda^d\sum_{|z|>1}
       (\lambda+|z|)^{-a}|f(x-z)| + \lambda^d\sum_{|z|\leq1}
       (\lambda+|z|)^{-a}|f(x-z)|\\
 &\le \lambda^d\sum_{|z|>1}|f(x-z)| + M\lambda^d
       \sum_{|z|\le1}(\lambda+|z|)^{-a}\\
 &\le C_{d,a}M+C_dM
 \le C_{d,a}M.
 \end{aligned}
\]
This proves absolute convergence of the potential $\mathcal G_\lambda f$
also for $|x|<2$, and gives uniform bounds for both $w = \mathcal G_\lambda f$ and $|w(x+\lambda e_j) - w(x)| / \lambda $.
Since $1\le1+|x|<3$ in this case, these bounds,
together with the estimates for $|x|\ge2$, prove inequalities 
\eqref{eq:rescaled-poisson-bounds}.
In particular, $w(x)\to0$ as $|x|\to\infty$ because
$d\ge3$.
\medskip

We finally verify the equation and uniqueness.
Since the series defining $w$ converges absolutely
at every point on $\Zd_\lambda$, by
\eqref{eq:rescaled-green-kernel},
\[
 \begin{aligned}
 (-\Delta_\lambda w)(x)
 &=\lambda^d\sum_{y\in\Zd_\lambda}
       (-\Delta_\lambda G_\lambda)(x-y)f(y)=\lambda^d\sum_{y\in\Zd_\lambda}
       \lambda^{-d}\mathbf1_{\{x=y\}}f(y)
 =f(x).
 \end{aligned}
\]
If $\widetilde w$ is another solution such that $\widetilde w (x) \to 0$, the function $n\mapsto(w-\widetilde w)(\lambda n)$ is harmonic
on $\Zd$ and tends to zero at infinity.
Applying Lemma~\ref{lem:maximum-principle} to this
function and its negative gives $w=\widetilde w$.
\end{proof}

\section{Proof of Lemma \ref{lem:interpolation}}\label{app:multilinearl_int}

\begin{proof}
Continuity follows directly from its definition. Consider the cubes $\lambda(n+[0,1]^d)$ and $\lambda(n+e_j+[0,1]^d)$. 

Let $x= \lambda n \in \Zd_\lambda $, hence we can take $t=0$.
Since $\theta_0(0)=1$ and $\theta_1(0)=0$, only the
term $\sigma=0$ remains. Thus
\[
 (I_\lambda u)(\lambda n)=u(\lambda n),
 \qquad n\in\Zd.
\]
We next verify preservation of bounds.
Since $0\le t_i\le1$, both $\theta_0(t_i)=1-t_i$
and $\theta_1(t_i)=t_i$ are nonnegative.
Consequently, every weight $\prod_{i=1}^d\theta_{\sigma_i}(t_i)$ is nonnegative.
Moreover, notice that,
\[
 \begin{aligned}
 \sum_{\sigma\in\{0,1\}^d}
       \prod_{i=1}^d\theta_{\sigma_i}(t_i)
 &=\sum_{\sigma_1=0}^1\cdots\sum_{\sigma_d=0}^1
       \theta_{\sigma_1}(t_1)\cdots\theta_{\sigma_d}(t_d)\\
 &=\prod_{i=1}^d
       \bigl(\theta_0(t_i)+\theta_1(t_i)\bigr)\\
 &=\prod_{i=1}^d\bigl((1-t_i)+t_i\bigr)=1.
 \end{aligned}
\]
Hence if $m\le u(x)\le M$ for every $x \in \Zd_\lambda$, is clear that
$$  m \leq (I_\lambda u)\bigl(\lambda(n+t)\bigr) \leq M,$$
thus proving the preservation of lower and upper bounds.

\medskip

Now we prove (i). Let $R>\sqrt d\,\lambda$, since for almost every 
$x\in B_R$ we can assume that there exist $n\in\Zd$ and
$t\in(0,1)^d$ such that $x=\lambda(n+t)$, we can differentiate and conclude that
\begin{align*}
 \frac{\partial}{\partial x_j}(I_\lambda u)(x)
 &=\frac1\lambda\frac{\partial}{\partial t_j}
       \bigl[(I_\lambda u)(\lambda(n+t))\bigr]\\
 &=\frac1\lambda
       \sum_{\sigma\in\{0,1\}^d}
       u\bigl(\lambda(n+\sigma)\bigr)
       \frac{\partial}{\partial t_j}
       \left(\prod_{i=1}^d\theta_{\sigma_i}(t_i)\right)\\
  &=\frac1\lambda
       \sum_{\sigma\in\{0,1\}^d}
       u\bigl(\lambda(n+\sigma)\bigr)
       \theta_{\sigma_j}'(t_j)
       \prod_{i\ne j}\theta_{\sigma_i}(t_i).
\end{align*}
Since $\theta_0'=-1$ and $\theta_1'=1$, splitting the
sum according to whether $\sigma_j=0$ or $\sigma_j=1$
yields
\begin{align*}
 \frac{\partial}{\partial x_j}(I_\lambda u)(x)
 &=\frac1\lambda
   \sum_{\substack{\sigma\in\{0,1\}^d\\\sigma_j=1}}
   u\bigl(\lambda(n+\sigma)\bigr)
   \prod_{i\ne j}\theta_{\sigma_i}(t_i)-\frac1\lambda
   \sum_{\substack{\sigma\in\{0,1\}^d\\\sigma_j=0}}
   u\bigl(\lambda(n+\sigma)\bigr)
   \prod_{i\ne j}\theta_{\sigma_i}(t_i).
\end{align*}

In the first sum, write $\sigma=\tau+e_j$, where
$\tau\in\{0,1\}^d$ and $\tau_j=0$.
For $i\ne j$, we have $\sigma_i=\tau_i$, so the
remaining weights are unchanged. Thus
\[
 \sum_{\substack{\sigma\in\{0,1\}^d\\\sigma_j=1}}
 u\bigl(\lambda(n+\sigma)\bigr)
 \prod_{i\ne j}\theta_{\sigma_i}(t_i)
 =
 \sum_{\substack{\tau\in\{0,1\}^d\\\tau_j=0}}
 u\bigl(\lambda(n+\tau+e_j)\bigr)
 \prod_{i\ne j}\theta_{\tau_i}(t_i).
\]
Renaming $\tau$ as $\sigma$, and combining both sums we can conclude that
\begin{equation}\label{equation_partial_derivative_}
     \frac{\partial}{\partial x_j}(I_\lambda u)(x)
 =
 \sum_{\substack{\sigma\in\{0,1\}^d\\\sigma_j=0}}
 \frac{
 u(\lambda(n+\sigma+e_j))-u(\lambda(n+\sigma))
 }{\lambda}
 \prod_{i\ne j}\theta_{\sigma_i}(t_i).
\end{equation}

Notice that for every $\tau \in \{0,1\}^d $, we have
\begin{align*}
    |\lambda (n+\tau)| & \leq  |\lambda(n+\tau)-\lambda(n+t)| + |x|\leq \lambda \sqrt{d} + R < 2R.
\end{align*}

Moreover, since $\tau_j=0$, we have
$\tau+e_j\in\{0,1\}^d$. Thus, the same argument gives
\[
|\lambda(n+\tau+e_j)|
\le \lambda|\tau+e_j-t|+|x|
\le \lambda\sqrt d+R<2R.
\]
Consequently, both $\lambda(n+\tau)$ and
$\lambda(n+\tau+e_j)$ belong to $B_{2R}$,
so the inequality \eqref{ineq_s} can be applied, hence using this last inequality and that $\sum_{\sigma\in\{0,1\}^d}
       \prod_{i=1}^d\theta_{\sigma_i}(t_i) = 1$, we get
$$ \left| \frac{\partial}{\partial x_j}(I_\lambda u)(x)\right| \leq L,$$
and therefore, for a.e. $x\in B_R$,
$$ |\nabla I_\lambda u(x)| =
\sqrt{ \sum_{j=1}^d \left| \frac{\partial}{\partial x_j}(I_\lambda u)(x)\right|^2}
\leq \sqrt{d} L. $$
\medskip

Since $I_\lambda u$ is continuous and piecewise multilinear,
applying the mean value theorem along the segment joining
$x,y\in B_R$, yields
\[
|I_\lambda u(x)-I_\lambda u(y)|
\le \sqrt d\,L|x-y|.
\]
This proves (i).

\medskip

(ii) follows directly by let $x,y\in\Rd$ and choose $R>\max\{|x|,|y|,\sqrt d\,\lambda\}.$

\medskip

Finally, to prove (iii), let $x=\lambda(n+t)$, with
$n\in\Zd$ and $t\in[0,1]^d$. Since $0<\lambda\le1$,
for every $\sigma\in\{0,1\}^d$ we have
\[
\begin{aligned}
|\lambda(n+\sigma)-x|
&=\lambda|\sigma-t| \le\lambda\sqrt d\le\sqrt d.
\end{aligned}
\]
Consequently,
$$ 1+|x| \leq 1+ |\lambda (n+\sigma) - x| + |\lambda (n+\sigma)| \leq (1+\sqrt{d})(1+|\lambda (n+\sigma)|)$$

By using the bound for $u$ in \eqref{conditions_3}, and that $d\geq 3 $, we get
\[
|u(\lambda(n+\sigma))|
\le M(1+|\lambda(n+\sigma)|)^{2-d}
\le CM(1+|x|)^{2-d}.
\]
Therefore, from the definition of $I_\lambda u$,
\begin{align*}
|I_\lambda u(x)|
&\le\sum_{\sigma\in\{0,1\}^d}
|u(\lambda(n+\sigma))|
\prod_{i=1}^d\theta_{\sigma_i}(t_i)\leq CM(1+|x|)^{2-d}.
\end{align*}

Similarly, for $\sigma_j=0$, the bounds in \eqref{conditions_3} give
\[
\frac{|u(\lambda(n+\sigma+e_j))
-u(\lambda(n+\sigma))|}{\lambda}
\le M(1+|\lambda(n+\sigma)|)^{1-d}
\le CM(1+|x|)^{1-d}.
\]
Thus, by using this inequality in the formula for the partial derivatives \eqref{equation_partial_derivative_}, we have
\begin{align*}
\left|\frac{\partial}{\partial x_j}
(I_\lambda u)(x)\right|
&\le CM(1+|x|)^{1-d}.
\end{align*}
Consequently,
\[
|\nabla I_\lambda u(x)|
\le CM(1+|x|)^{1-d},\quad \text{for a.e. } x \in \Rd.
\]
This proves \eqref{eq:interpolation-weighted-bounds}
and completes the proof.

\end{proof}

\section{Proof of Proposition~\ref{prop:approximate-profile}}
\label{app:approximate-profile}

\begin{proof}
Since $|\phi|\le U/2$, we have $U+\phi\ge U/2>0$, so
$\mathscr F_h$ is well defined. Furthermore, by the definitions of the terms involved, is direct that
$$ E_h + L_h \phi +\varepsilon g - r(\phi,\varepsilon) = -\Delta_h (U+\phi) - (U+\phi)^{\pc -\varepsilon} = \mathscr F_h (\phi,\varepsilon),$$
hence \eqref{eq:exponent-error} follows.

\medskip

To estimate $E_h$, notice that for any $x \in \Zd_h$, by Taylor's expansion
$$ \frac{U(x + he_{j}) + U(x - he_{j}) - 2 U(x)}{h^2} = \partial_j^2 U(x) + \frac{h^2 }{12} \partial_j^{4} U(x) + O\Bigl(h^4\sup_{|y-x|\le h}|U^{(6)}(y)|\Bigr),$$
hence by summing over $j \in \{1,\dots,d\}$, applying the known inequalities \eqref{eq:inequality_U_derivative}, and that $1+|y|\asymp1+|x|$ for $|y-x|\le h\le1$, we can conclude that
$$ \Delta_h U (x) = \Delta U(x)  + \frac{h^2}{12} \sum_{j=1}^d \partial_j^{4} U(x) + O (h^4 (1+|x|)^{-d-4}). $$
Now since $E_h := -\Delta_h U - U^{p_c} = -\Delta_h U + \Delta U$, we get \eqref{eq:consistency}.
\medskip

At last, for the term $r(\phi,\varepsilon)$, let $x \in \Zd_h$ be fixed and set
$$ F_x(s,t)=[U(x)(1+s)]^{\pc-t}.$$
With the change of variables $s=\phi(x)/U(x)$ and
$t=\varepsilon$, we have
\[
 F_x(s,t)=(U(x)+\phi(x))^{\pc-\varepsilon},
\]
while
\[
 F_x(0,0)=U(x)^{\pc},\qquad
 \partial_sF_x(0,0)=\pc U(x)^{\pc},\qquad
 \partial_tF_x(0,0)=-g(x).
\]

With this, by the definition of $r(\phi,\varepsilon)$,
\[
 r(\phi,\varepsilon)(x)
 =F_x(s,t)-F_x(0,0)
       -\partial_sF_x(0,0)s-\partial_tF_x(0,0)t,
\]
but notice that by doing the Taylor expansion of $F_x$ at $(0,0)$ it follows that
\[
 \begin{aligned}
 F_x(s,t)
 &=F_x(0,0)+\partial_sF_x(0,0)s
             +\partial_tF_x(0,0)t+\frac12D^2F_x(\theta s,\theta t)
                    [(s,t),(s,t)],
 \end{aligned}
\]
for some $\theta\in(0,1)$. With this is clear that
\[
 r(\phi,\varepsilon)(x)
 =\frac12D^2F_x(\theta s,\theta t)[(s,t),(s,t)].
\]
To estimate this uniformly in $x$, we bound
the second derivatives of $F_x$ along the segment
joining $(0,0)$ to $(s,t)$.
\medskip

Direct differentiation gives
\[
 \begin{aligned}
 \partial_{ss}F_x
 &=\frac{(\pc-t)(\pc-t-1)}{(1+s)^2}F_x,\\
 \partial_{st}F_x
 &=-\frac{1+(\pc-t)\log(U(x)(1+s))}{1+s}F_x,\\
 \partial_{tt}F_x
 &=\bigl[\log(U(x)(1+s))\bigr]^2F_x.
 \end{aligned}
\]
For $|s|\le1/2$ and $|t|\le\varepsilon_0$, the denominators
are bounded away from zero and also $F_x\le CU(x)^{\pc-t}$. Hence, since $|\log(U(x)(1+s))| \leq |\log U(x)| + |\log(1+s)|$, we can conclude that
\[
 |D^2F_x(s,t)|
 \le CU(x)^{\pc-t}\bigl(1+|\log U(x)|^2\bigr).
\]
Now, since $U(x)\asymp(1+|x|)^{-\kappa}$ and $\kappa\pc=d+2$,
taking $\varepsilon_0<1/(2\kappa)$ gives
\[
 U(x)^{\pc-t}
 \le C(1+|x|)^{-d-2+\kappa\varepsilon_0}
 \le C(1+|x|)^{-d-3/2}.
\]
Moreover, $|\log U(x)|\le C(1+\log(1+|x|))$, so
\[
 1+|\log U(x)|^2\le C(1+|x|)^{1/2}.
\]
Combining these bounds yields
\begin{equation}\label{eq:relative-hessian}
 |D^2F_x(s,t)|\le C(1+|x|)^{-d-1}.
\end{equation}
The same estimate holds at $(\theta s,\theta t)$ for
every $\theta\in[0,1]$, thus $r(\phi,\varepsilon)$ satisfies
\[
 |r(\phi,\varepsilon)(x)|
 \le \frac12|D^2F_x(\theta s,\theta t)|(s^2+t^2)
 \le C(s^2+t^2)(1+|x|)^{-d-1}.
\]
with $C$ independent of $x$. Substituting
$s=\phi(x)/U(x)$ and $t=\varepsilon$, we obtain
\[
 \begin{aligned}
 |r(\phi,\varepsilon)(x)|
 \le C\left(\frac{|\phi(x)|^2}{U(x)^2}
                  +|\varepsilon|^2\right)(1+|x|)^{-d-1}\le C\left(\frac{|\phi(x)|}{U(x)}
                  +|\varepsilon|\right)^2(1+|x|)^{-d-1}.
 \end{aligned}
\]
This proves \eqref{eq:pointwise-remainder}.
Finally, the same decay bounds give
\[
 |g(x)|=U(x)^{\pc}|\log U(x)|
 \le C(1+|x|)^{-d-1}.
\]

\end{proof}


\begin{thebibliography}{99}
\small

\bibitem{CGS} L. A. Caffarelli, B. Gidas, and J. Spruck,
Asymptotic symmetry and local behavior of semilinear elliptic
equations with critical Sobolev growth,
\emph{Comm. Pure Appl. Math.} \textbf{42} (1989), 271--297.
\href{https://doi.org/10.1002/cpa.3160420304}{doi:10.1002/cpa.3160420304}.

\bibitem{ChenLin1998}
C.-C. Chen and C.-S. Lin,
\emph{Estimate of the conformal scalar curvature equation via the
method of moving planes. II},
J. Differential Geom. \textbf{49} (1998), no.~1, 115--178.

\bibitem{CHZ} H. Chen, B. Hua, and F. Zhou,
\emph{On positive solutions of Lane--Emden equations on the integer
lattice graphs}, arXiv:2510.08947v4, 2026.
\href{https://arxiv.org/html/2510.08947v4}{arXiv:2510.08947v4}.

\bibitem{GS} B. Gidas and J. Spruck,
Global and local behavior of positive solutions of nonlinear
elliptic equations, \emph{Comm. Pure Appl. Math.}
\textbf{34} (1981), 525--598.
\href{https://doi.org/10.1002/cpa.3160340406}{doi:10.1002/cpa.3160340406}.

\bibitem{GT} D. Gilbarg and N. S. Trudinger,
\emph{Elliptic Partial Differential Equations of Second Order},
Classics in Mathematics, Springer-Verlag, Berlin, 2001.
\href{https://doi.org/10.1007/978-3-642-61798-0}
{doi:10.1007/978-3-642-61798-0}.

\bibitem{GHHS}
Q. Gu, L. Hao, X. Huang, and Y. Sun,
Flow Decomposition, Green Testing, and Lane--Emden
Inequalities on Weighted Graphs,
preprint, arXiv:2604.24932v4 (2026).
\href{https://arxiv.org/abs/2604.24932v4}
{arXiv:2604.24932v4}.

\bibitem{GHS} Q. Gu, X. Huang, and Y. Sun,
Semi-linear elliptic inequalities on weighted graphs,
\emph{Calc. Var. Partial Differential Equations}
\textbf{62} (2023), article 42.
\href{https://doi.org/10.1007/s00526-022-02384-4}{doi:10.1007/s00526-022-02384-4}.

\bibitem{HJ} Z. He and C. Ji,
\emph{Singular limit of lattice graphs and its application to
critical Lane--Emden equations on lattice graphs},
arXiv:2606.03150v3, 2026.
\href{https://arxiv.org/html/2606.03150v3}{arXiv:2606.03150v3}.

\bibitem{HL} B. Hua and R. Li,
The existence of extremal functions for discrete Sobolev inequalities
on lattice graphs,
\href{https://doi.org/10.1016/j.jde.2021.10.016}{\emph{J. Differential Equations}
\textbf{305} (2021), 224--241}.

\bibitem{JL} D. D. Joseph and T. S. Lundgren,
Quasilinear Dirichlet problems driven by positive sources,
\emph{Arch. Rational Mech. Anal.}
\textbf{49} (1973), 241--269.
\href{https://doi.org/10.1007/BF00250508}
{doi:10.1007/BF00250508}.

\bibitem{LL} G. F. Lawler and V. Limic,
\emph{Random Walk: A Modern Introduction}, Cambridge University
Press, 2010.
\href{https://math.uchicago.edu/~lawler/srwbook10.pdf}{Author-hosted text}.

\bibitem{MP98} E. Mitidieri and S. I. Pohozaev,
The absence of global positive solutions to quasilinear
elliptic inequalities,
\emph{Dokl. Math.}
\textbf{57} (1998), no.~2, 250--253.
\href{https://hdl.handle.net/11368/1697523}
{Institutional record}.

\bibitem{MPS}
D. D. Monticelli, F. Punzo, and J. Somaglia,
Nonexistence results for semilinear elliptic equations
on weighted graphs,
\emph{Math. Ann.}
\textbf{393} (2025), 3395--3418.
\href{https://doi.org/10.1007/s00208-025-03303-6}
{doi:10.1007/s00208-025-03303-6}.

\end{thebibliography}
\end{document}